\documentclass[11pt]{amsart}
\usepackage{geometry}
\usepackage[T1]{fontenc}
\usepackage[utf8]{inputenc}
\usepackage[english]{babel}
\usepackage{lmodern,microtype}
\usepackage{amsmath,amssymb,amsthm}
\usepackage{booktabs,array}
\usepackage[hypertexnames=false,hidelinks]{hyperref}

\theoremstyle{plain}
\newtheorem{theorem}{Theorem}[section]
\newtheorem{lemma}[theorem]{Lemma}
\newtheorem{proposition}[theorem]{Proposition}
\newtheorem{corollary}[theorem]{Corollary}
\theoremstyle{definition}

\newtheorem{remark}[theorem]{Remark}

\newcommand{\C}{\mathbb{C}}
\newcommand{\PP}{\mathbb{P}}
\newcommand{\p}{\mathbb{P}}
\newcommand{\QQ}{\mathbb{Q}}
\newcommand{\Z}{\mathbb{Z}}
\newcommand{\F}{\mathbb{F}}
\newcommand{\Sc}{\mathcal{S}}
\newcommand{\OO}{\mathcal{O}}
\newcommand{\one}{\mathbf{1}}
\newcommand{\sm}{\mathrm{sm}}
\DeclareMathOperator{\NS}{NS}
\DeclareMathOperator{\Sym}{Sym}
\DeclareMathOperator{\Res}{Res}

\DeclareMathOperator{\Div}{div}
\DeclareMathOperator{\Pic}{Pic}

\DeclareMathOperator{\Bl}{Bl}

\usepackage{xcolor}

\title[Explicit Scorza quartics]{Explicit Scorza quartics}

\author[M. G. Cottone]{Marco G.\ Cottone}
\address{Dipartimento di Matematica e Fisica, Universit\`a Roma Tre, Largo San Leonardo Murialdo 1,
00146 Roma, Italy}
\email{marcocottone14@gmail.com}

\author[F. Russo]{Francesco Russo}
\address{Dipartimento di Matematica e Informatica, Universit\`a degli Studi di Catania,
Viale A. Doria 5, 95125 Catania, Italy}
\email{francesco.russo@unict.it}
\thanks{FR is a member of the G.N.S.A.G.A. of INdAM\@.}

\begin{document}

\begin{abstract}
We recover the Scorza quartic of a nonhyperelliptic spin curve of
genus $g$ with ineffective theta characteristic and reduced Scorza
correspondence from $g$ general fibres of the correspondence. This
number is optimal. A construction by contact curves on a split quadric
proves the unirationality of $\mathcal S_4^+$ over $\mathbb Q$.
A second construction uses the common secants of a rational space
quartic and a twisted cubic. We obtain smooth Scorza quartics over
$\mathbb Q$ in genera four through seven, giving new proofs of generic
smoothness in these genera. Two of the resulting quartic K3 surfaces
have geometric Picard number one. The invariant spin structure on
Bring's curve gives a surface of Picard number nineteen. In every
even genus at least four, cyclic triple covers yield Scorza quartics
singular along two disjoint linear spaces.
\end{abstract}

\maketitle

\section*{Introduction}

How many fibres of the Scorza correspondence determine the associated
quartic? We give a sharp answer. To our knowledge, our constructions
give the first explicit equations over $\QQ$ for smooth Scorza
quartics in genera four through seven.
Scorza introduced the construction for plane quartics~\cite{Sc1899},
studied the correspondence~\cite{Sc1899a} and extended the construction
to arbitrary genus~\cite{Sc1900}.

Let $C$ be a smooth nonhyperelliptic curve of genus $g\ge3$ and
$\eta$ an ineffective theta characteristic on $C$.
For each $x\in C$ the unique effective divisor $D_x\in|\eta(x)|$
has degree $g$. As $x$ varies, these divisors are the fibres of the
Scorza correspondence $I_\eta\subset C\times C$. For $y\in D_x$
the sum $(D_x-y)+(D_y-x)$ is the divisor of a canonical form
$h_{x,y}$, unique up to scale. Scorza's condition asks that the
second polar of a quartic at $(x,y)$ be proportional to $h_{x,y}^2$. Each
fibre thus supplies a finite system of linear equations in the
coefficients of the quartic.

Dolgachev and Kanev formulated geometric conditions for the
construction of the quartic in arbitrary genus~\cite{DK}. Takagi
and Zucconi established them for a general even spin curve by
studying trigonal curves on the plane of lines of a quintic del Pezzo
threefold~\cite{TZlines,TZspin}. The problem of making the construction
explicit was raised by Dolgachev, as recorded by
Zucconi~\cite[\S3.8.1]{Zuc18}. For the plane case see~\cite{Ott}.
Farkas and Izadi~\cite[p.~5 and Theorem~0.6]{FI} expressed the general
Scorza quartic in terms of the Taylor expansion of a theta function
and asked whether it is smooth.

Why does reconstruction from finitely many fibres work?
By~\cite[Proposition~1.2]{CR}, the theta quartic $Q_\eta$ is a nonzero
solution of the full system. Whenever the equations from the chosen
fibres have a one-dimensional kernel, it must therefore be $\C Q_\eta$.

Our first result determines the entire kernel for general fibres.
Suppose $I_\eta$ is reduced and let $U$ be the span of the canonical
evaluation vectors at $r$ general points of $C$, where $2\le r\le g$.
The space of quartics satisfying the equations over these points is
\[
  \C Q_\eta\oplus\Sym^4(U^\perp),\qquad
  \text{of dimension }\ 1+\binom{g-r+3}{4}.
\]
Thus $g$ general fibres suffice and fewer than $g$ fibres never do
(Theorem~\ref{thm:sampling}). For a specific choice of fibres we
can check the rank directly. We write the equations over the ground
field without adjoining the individual points of each divisor $D_x$.
This allows us to compute over $\QQ$ and to use reduction modulo
primes to verify ranks and smoothness.

Both geometric constructions start with a smooth rational quartic
on a quadric in $\PP^3$. In Section~\ref{sec:example} we use it as
a contact curve. On a split quadric we prescribe six points of tangency
between a curve $\Gamma$ of type $(1,3)$ and a smooth canonical curve
$C$ of type $(3,3)$. Writing $\Gamma|_C=2Z$, we obtain the ineffective
theta characteristic $\eta=\OO_C(1,2)(-Z)$.
Varying the data gives a dominant rational map
\[
                 \PP^{16}_{\QQ}\dashrightarrow\Sc_4^+
\]
with seven-dimensional general fibre (Theorem~\ref{thm:unirational}).
In particular $\Sc_4^+$ is unirational over $\QQ$, and the spin curves
obtained with all six contact points rational are Zariski dense.
This complements the rationality theorem of Takagi and Zucconi over
$\C$~\cite{TZrat}. In one example, four rational points of $C$ give
successive ranks $16,29,33,34$ in the $35$-dimensional space of
quartic forms. This realizes the minimum of four fibres predicted
by Theorem~\ref{thm:sampling}.

In Section~\ref{sec:trig} we use the secants of a rational quartic
$D\subset\PP^3$. The cubics through $D$ define a birational map
to the quintic del Pezzo threefold. We identify its plane of lines
with $\Sym^2D$. We keep $D$ fixed and choose four twisted cubics $E$
meeting $D$ in $k=3,2,1,0$ points, respectively. For each $E$,
a symmetric $3\times3$ matrix of cubic forms on $\Sym^2D$ describes
both the plane model and its nodes. Its determinant cuts out the
secants of $D$ meeting $E$. Removing $k$ fixed lines leaves a nodal curve of degree
$9-k$, whose nodes are precisely the rank-one points off the fixed
lines. Its normalization has genus $g=7-k$ and maps with degree three
to $E$. A bilinear factor of the incidence equation for two secants
then recovers the divisors $D_x$ by residual intersection.

For each $g\in\{4,5,6,7\}$ we obtain equations over $\QQ$ for a
trigonal spin curve and its smooth Scorza quartic. In each case we
also exhibit a reduced fibre of the Scorza correspondence.
By Lemma~\ref{lem:open}, a single trigonal example with these
properties suffices to prove smoothness of the Scorza quartic on
a dense open subset of $\Sc_g^+$. This gives new proofs of generic
smoothness in these four genera (Corollary~\ref{cor:smooth4} and
Theorem~\ref{thm:smooth567}). We use the algebraicity of the theta
quartic proved in~\cite[Proposition~1.5]{CR}. The argument is
independent of the degeneration used in~\cite[Theorem~2.3]{CR}
to prove generic smoothness in all genera.

In genus four the contact and secant constructions each give a smooth
quartic K3 surface over $\QQ$ with
$\NS(X_{\overline{\QQ}})=\Z\,[\OO_X(1)]$
(Theorem~\ref{thm:example-picard} and Proposition~\ref{prop:secant-picard}).
It follows that the Scorza surface of a very general even spin curve
of genus four has Picard number one (Corollary~\ref{cor:general-picard}).
The unique $S_5$-invariant theta characteristic on Bring's curve gives
a different Picard number. Writing $p_j=\sum_{i=1}^5 x_i^j$, we identify
its Scorza surface as
\[
             p_1=5p_4-3p_2^2=0\qquad\text{in }\PP^4
\]
and prove that it has geometric Picard number $19$
(Theorem~\ref{thm:bring}).

Finally, in every even genus $g\ge4$ we construct a $(g-1)$-dimensional
family of cyclic triple covers with an invariant ineffective theta
characteristic. The two eigenspaces of canonical differentials force
the quartic to have bidegree $(2,2)$. It is therefore singular along
two disjoint copies of $\PP^{g/2-1}$ (Theorem~\ref{thm:even}).
These families give explicit examples of the singular Scorza quartics
whose existence in every genus $g\ge3$ is proved
in~\cite[Theorem~3.6]{CR}.

\medskip
\noindent\textbf{Acknowledgements.} MGC is grateful to the Scuola Superiore di Catania for its support
throughout his studies.
FR is grateful to G.~Ottaviani, E.~Sernesi
and F.~Zucconi for the wonderful lectures on Scorza's contributions to this
fascinating topic at the meeting~\cite{Catania2016}, which deeply influenced his
perspective on the subject and were the starting point of this long-term
project. FR was partially supported by the EU -- NextGenerationEU under the MUR
PRIN 2022 program (Grant No.~20223B5S8L, project title: \emph{Birational
geometry of moduli spaces and special varieties}, CUP E53D23005410006).
We thank Anthropic and OpenAI for the (limited but) free usage program for
scientists.

\section{Spin curves and reconstruction from finitely many fibres}\label{sec:prelim}

\subsection{The polar condition}
We work over $\C$ unless a field of definition is specified. We write
$\Sc_g^+$ for the coarse moduli space of smooth even spin curves and $N_g$
for the open subset where the theta characteristic is ineffective.
Thus a pair $(C,\eta)\in N_g$ consists of a smooth connected curve of genus
$g$ and a line bundle $\eta$ with $\eta^{\otimes 2}\simeq\omega_C$ and
$h^0(C,\eta)=0$. Over $\QQ$ we use the corresponding coarse moduli space
over $\QQ$. All assertions about smoothness, irreducibility and Picard
numbers of our examples are geometric unless otherwise specified.

Let $g\ge3$ and put $V_C=H^0(C,\omega_C)^\vee$. We write $\omega(x)\in V_C$
for a nonzero evaluation vector at $x\in C$, defined up to scale.
By Riemann--Roch the linear system $|\eta(x)|$ consists of one effective
divisor $D_x$ of degree $g$. The Scorza correspondence
\[
 I_\eta=\{(x,y)\in C\times C:h^0(C,\eta(x-y))>0\}
\]
has scheme-theoretic fibre $D_x$ over $x$. It is symmetric by Serre
duality and disjoint from the diagonal. Both projections are finite flat
of degree $g$ (see~\cite[\S7.1]{DK} and~\cite[Remark~3.2]{CR}).
For $(x,y)\in I_\eta$ the two effective divisors $D_x-y$ and $D_y-x$
add up to the divisor of a canonical form $h_{x,y}$, unique up to scale.

For the rest of this section suppose that $C$ is nonhyperelliptic. For $G\in\Sym^4 V_C^\vee$ let
$\Phi_G$ be the symmetric four-linear form with $\Phi_G(z,z,z,z)=G(z)$.
Scorza's condition on the second polars is the linear system
\begin{equation}\tag{S}\label{eq:S}
 P_{x,y}G:=\partial_{\omega(x)}\partial_{\omega(y)}G
 =12\Phi_G(\omega(x),\omega(y),z,z)\in\C h_{x,y}^2
 \qquad ((x,y)\in I_\eta).
\end{equation}
Following~\cite{CR}, when the solution space is one-dimensional we call any
generator $F(C,\eta)$ the Scorza quartic and use the same name for
its zero locus in $\PP(V_C)$.

For an ineffective spin curve, let $\theta_\eta$ be the theta function with characteristic $\eta$ on the universal cover of its Jacobian. The theta quartic is the intrinsic form
\[
 Q_\eta=-\left[\log\frac{\theta_\eta(z)}{\theta_\eta(0)}\right]_4
 \in\Sym^4 V_C^\vee ,
\]
where the subscript denotes the homogeneous term of degree four.
Farkas and Izadi identified its projective class with the Scorza
quartic for a general even spin curve~\cite[Theorem~0.6]{FI}.
For an individual example we use the following pointwise results.

\begin{proposition}[{\cite[Propositions~1.2 and~1.5]{CR}}]\label{prop:polar-property}
For every smooth nonhyperelliptic curve with an ineffective theta
characteristic, $Q_\eta$ is invariant under the automorphisms preserving
$\eta$ and $P_{x,y}Q_\eta$ is a \emph{nonzero} multiple of $h_{x,y}^2$
at every pair of $I_\eta$. In particular $Q_\eta$ is a nonzero solution
of~\eqref{eq:S}. The theta quartics vary algebraically in families of
ineffective spin curves. The locus $N_g^{\sm}\subset N_g$ where
$V(Q_\eta)$ is smooth is Zariski open.
\end{proposition}

\begin{lemma}\label{lem:onefibre}
If one fibre $D_{x_0}$ is reduced, then $I_\eta$ is reduced. In this case
the solution space of~\eqref{eq:S} is $\C Q_\eta$.
\end{lemma}
\begin{proof}
Reducedness of the fibre is open for the finite flat projection, so
$D_x$ is reduced for general $x$. The assertions follow from
\cite[Lemma~3.1 and Remark~3.2]{CR}, applied to $Q_\eta$.
\end{proof}

\subsection{How many fibres determine the quartic?}
Lemma~\ref{lem:onefibre} concerns uniqueness for the \emph{full} system.
To recover its solution from a finite subsystem we must also control
the quartics that satisfy only the selected equations. If $D_x$ is
reduced, the vectors $\omega(y)$ for $y\in D_x$ form a basis of $V_C$
since
\[
 H^0(C,\omega_C(-D_x))\simeq H^0(C,\eta(-x))=0 .
\]

\begin{theorem}[Reconstruction from fibres]\label{thm:sampling}
Suppose $I_\eta$ is reduced. For $2\le r\le g$ and general
$x_1,\ldots,x_r\in C$, let $U=\langle\omega(x_1),\ldots,\omega(x_r)\rangle$.
The space of quartics satisfying~\eqref{eq:S} at all pairs above these
$r$ points is
\[
 \C Q_\eta\ \oplus\ \Sym^4(U^\perp),\qquad
 U^\perp=\{\ell\in V_C^\vee:\ell|_U=0\}.
\]
It has dimension $1+\binom{g-r+3}{4}$. Thus $g$ general fibres
determine the quartic up to scale. No choice of fewer than $g$ fibres suffices.
\end{theorem}

\begin{proof}
We adapt the symmetry argument of~\cite[Lemma~3.1]{CR}.
For $a=(x,y)\in I_\eta$ put $w_a=\omega(x)\omega(y)\in\Sym^2 V_C$
and $h_a=h_{x,y}$. Write $T_G$ for the middle catalecticant of $G$,
given by contraction with $\Phi_G$. For a solution of the selected
equations, Proposition~\ref{prop:polar-property} gives scalars $\lambda_a$
such that $T_G(w_a)=\lambda_a T_{Q_\eta}(w_a)$ for each selected pair.
By symmetry,
\[
 (\lambda_a-\lambda_b)\langle T_{Q_\eta}(w_a),w_b\rangle=0 .
\]
For fixed $a$, the pairing with $b=(u,v)$ vanishes precisely when
$u$ or $v$ lies in the zero divisor of $h_a$. There are only finitely
many such $b$ since both projections are finite. Thus the closed locus
of vanishing in $I_\eta\times I_\eta$ has dimension at most one and so
does its image in $C\times C$ under the two first projections.
Consequently, for general $x_1,\ldots,x_r$ the pairing is nonzero
for all pairs belonging to distinct selected fibres. As $r\ge2$,
comparison with a pair in another fibre shows that every $\lambda_a$
has the same value $\lambda$.

The selected fibres are reduced. The basis property above gives
$T_{G-\lambda Q_\eta}(\omega(x_i)v)=0$ for every $v\in V_C$ and every $i$.
Equivalently, $G-\lambda Q_\eta$ is pulled back from $V_C/U$.
Conversely all such pullbacks have zero second polars on the selected
fibres, whereas those of $Q_\eta$ are nonzero. This proves the direct sum.
The canonical curve is nondegenerate, so $\dim U=r$ for general points.
Finally, for any choice of fewer than $g$ points there is a nonzero
linear form $\ell$ vanishing on their evaluation vectors. Then $\ell^4$
satisfies every selected equation and is independent of $Q_\eta$.
\end{proof}

\subsection{Linear equations over the ground field}\label{subsec:linear}

For a monomial $X^\alpha$ with $|\alpha|=4$,
\[
  \Phi_{X^\alpha}(a,b,c,d)=\frac{\alpha!}{24}\sum a_{i_1}b_{i_2}c_{i_3}d_{i_4},
\]
the sum running over the distinct orderings $(i_1,\dots,i_4)$ of the multiset in which $k$ appears
$\alpha_k$ times.

\begin{lemma}\label{lem:polar-conditions}
Let $C$ be a nonhyperelliptic curve of genus $g\ge3$ with an ineffective theta characteristic
$\eta$, let $x\in C$ with $D_x=y_1+\cdots+y_g$ reduced and put $p_i=\omega(y_i)$. A quartic $G$
satisfies~\eqref{eq:S} at the pairs $(x,y_1),\dots,(x,y_g)$ if and only if
\[
  \Phi_G(\omega(x),p_i,p_j,p_k)=0
\]
for every multiset $\{i,j,k\}\subset\{1,\dots,g\}$ with at least two distinct elements.
\end{lemma}

\begin{proof}
As observed above, $p_1,\dots,p_g$ form a basis of $V_C$. The form
$h_{x,y_i}$ vanishes on $D_x-y_i$, hence at $p_j$ for $j\ne i$, and
$h_{x,y_i}(p_i)\ne0$ because $h_{x,y_i}\ne0$. So, if $z_1,\dots,z_g$ is the dual basis,
$h_{x,y_i}\in\C^*z_i$. Write $K(z)=\Phi_G(\omega(x),z,z,z)=\sum_{|m|=3}c_mz^m$. Then
$$P_{x,y_i}G=12\,\Phi_G(\omega(x),p_i,z,z)=4\,\partial K/\partial z_i$$ and~\eqref{eq:S} at
$(x,y_i)$ says that $c_m=0$ for every $m\ne3e_i$ with $m_i>0$. Taking all $i$, \eqref{eq:S} holds at
$(x,y_1),\dots,(x,y_g)$ if and only if $c_m=0$ for every $m$ not of the form $3e_i$. Since $c_m$ is a
nonzero multiple of $\Phi_G(\omega(x),p_i,p_j,p_k)$, where $\{i,j,k\}$ is the multiset defined by
$m$, the lemma follows.
\end{proof}

Equivalently, for $i\ne j$ and every $e\in V_C$ we impose
\[
 \Phi_G(\omega(x),p_i,p_j,e)=0 .
\]
For a spin curve over a number field $K$ and $x\in C(K)$, we can
write these equations over $K$ without splitting the fibre. Choose
a $K$-basis $e_1,\ldots,e_g$ of the dual of the canonical series and
suppose the fibre is given by a separable polynomial $R(t)\in K[t]$ of
degree $g$. Write the canonical coordinates of a point over a root $t_i$
as $p_i=B^{\mathsf t}v(t_i)$, where $v(t)=(1,t,\ldots,t^{g-1})^{\mathsf t}$
and the columns of $B$ give the coefficients of the coordinate functions
modulo $R$. Let $M$ be the matrix of multiplication by $t$ in
$K[t]/(R)$ in the power basis. For each basis vector $e$ put
\[
 H_e=(\Phi_G(\omega(x),e,e_j,e_k))_{j,k},\qquad L_e=BH_eB^{\mathsf t}.
\]
Then the required equations are the entries of
\begin{equation}\label{eq:comm}
 ML_e-L_eM^{\mathsf t}=0 .
\end{equation}
Indeed, $M^{\mathsf t}v(t_i)=t_iv(t_i)$, so evaluation on the left
and right at $v(t_i),v(t_j)$ gives
$(t_i-t_j)\Phi_G(\omega(x),p_i,p_j,e)$. The evaluation vectors
$v(t_i)$ form a Vandermonde basis. If the spin curve is defined over
$\QQ$ and $x$ is defined over a finite extension, we expand each
equation in a $\QQ$-basis of the extension to impose it at all conjugates.

For $n=\binom{g+3}{4}$, a matrix of such equations of rank $n-1$
certifies the answer even for specially chosen points. Indeed its
complex kernel contains $Q_\eta$ by Proposition~\ref{prop:polar-property}.
Thus the kernel equals the solution space of~\eqref{eq:S}. A nonzero
minor of order $n-1$ modulo a prime of good reduction for the matrix
suffices to certify this rank in characteristic zero.

\subsection{From one spin curve to the general spin curve}
\begin{lemma}\label{lem:open}
Suppose that one smooth nonhyperelliptic spin curve of genus $g\ge3$
with ineffective theta characteristic has a reduced fibre $D_x$
and smooth theta quartic. Then on a dense open subset of $\Sc_g^+$
the Scorza quartic exists, is proportional to the theta quartic and is
smooth. If the middle catalecticant is invertible in the example,
it is invertible on a possibly smaller dense open subset.
\end{lemma}

\begin{proof}
Work on the stack of smooth nonhyperelliptic ineffective spin curves.
In a pointed family, $h^1(\eta(x))=h^0(\eta(-x))=0$ and
$h^0(\eta(x))=1$. By cohomology and base change the unique divisors
$D_x$ form a relative effective Cartier divisor, finite flat of
degree $g$ over the pointed base. The points where the divisor is
reduced form an open set. Forgetting the marked point is smooth,
hence open. Thus the existence of one such fibre is an open condition
on the unpointed spin curve. Lemma~\ref{lem:onefibre} applies there.

By Proposition~\ref{prop:polar-property} the nonvanishing of the
discriminant of $Q_\eta$ and that of the determinant of its middle
catalecticant are open conditions. These isomorphism-invariant open
conditions descend to the coarse moduli space. Their relevant
intersection contains the given point and is therefore dense by
irreducibility of $\Sc_g^+$~\cite{Co}.
\end{proof}
\section{Contact curves and Scorza K3 surfaces over \texorpdfstring{$\QQ$}{Q}}\label{sec:example}

We construct a dominant family of even spin curves of genus four over
$\QQ$ using contact curves on a split quadric. We then choose one
rational member and recover its Scorza quartic from four fibres of the
correspondence. The resulting K3 surface has geometric Picard number
one. This also determines the Picard number for a very general spin
curve of genus four.

\subsection{Even spin curves on a quadric from contact curves}
Let $((s_0:s_1),(t_0:t_1))$ be bihomogeneous coordinates on $\PP^1\times\PP^1$ and let $\OO(a,b)$ be
the line bundle of bidegree $(a,b)$. A smooth curve $C\subset\PP^1\times\PP^1$ of bidegree $(3,3)$ has
genus four and $\omega_C\simeq\OO_C(1,1)$. Since $H^0(\OO(-2,-2))=H^1(\OO(-2,-2))=0$, restriction
$H^0(\OO(1,1))\to H^0(C,\omega_C)$ is an isomorphism, so the Segre map
\[
  (X_0,X_1,X_2,X_3)=(s_0t_0,\;s_0t_1,\;s_1t_0,\;s_1t_1)
\]
is the canonical embedding of $C$, whose image lies on the quadric $X_0X_3=X_1X_2$. In particular
$C$ is not hyperelliptic, $X_0,\dots,X_3$ is a basis of $V_C^\vee=H^0(C,\omega_C)$ and the elements
of $\Sym^4V_C^\vee$ are the quartic forms in $X_0,\dots,X_3$. For
$x=((a_0:a_1),(b_0:b_1))\in C$ the vector $\omega(x)$ is represented by
$(a_0b_0,a_0b_1,a_1b_0,a_1b_1)$.

\begin{lemma}\label{lem:contact}
Let $A,B$ be coprime binary cubics, so that $\Gamma=V(s_0A(t)-s_1B(t))$ is a smooth rational curve
of bidegree $(1,3)$ parametrized by $\gamma(t)=((B(t):A(t)),t)$. Let $N$ be a binary sextic with six
distinct roots and let $F$ be a form of bidegree $(3,3)$ defining a smooth curve $C$ such that
\[
  F(B(t),A(t),t)=c\,N(t)^2,\qquad c\ne0 .
\]
Let $D\subset C$ be the reduced divisor $\gamma(\{N=0\})$. Then $\Gamma|_C=2D$ and
$\eta=\OO_C(1,2)(-D)$ is a theta characteristic with $h^0(C,\eta)=0$. In particular $(C,\eta)\in N_4$.
\end{lemma}

\begin{proof}
Since $F\circ\gamma\ne0$, the curve $\Gamma$ is not contained in $C$ and $\Gamma|_C$ is the divisor of
zeros of $F\circ\gamma=cN^2$, that is $2D$. Hence
$\eta^{\otimes2}\simeq\OO_C(2,4)(-\Gamma|_C)\simeq\OO_C(1,1)\simeq\omega_C$. Restriction
$H^0(\OO(1,2))\to H^0(C,\OO_C(1,2))$ is injective because $H^0(\OO(-2,-1))=0$ and both spaces have
dimension six. For the target this follows from Riemann--Roch since $\deg\OO_C(1,2)=9>2g-2$. Thus $H^0(C,\eta)$ is the
space of forms $H$ of bidegree $(1,2)$ vanishing on $D$. For such an $H$ the binary quintic
$H\circ\gamma$ vanishes at the six roots of $N$. Hence $H\circ\gamma=0$, so $s_0A-s_1B$ divides $H$,
which forces $H=0$ for bidegree reasons.
\end{proof}

\subsection{The parameter space of contact curves}

\begin{theorem}[Unirationality over $\QQ$]\label{thm:unirational}
The coarse moduli space $\Sc_4^+$ is unirational over $\QQ$.
More precisely, the contact construction of Lemma~\ref{lem:contact}
defines a dominant rational map over $\QQ$
\[
       \PP^{16}_{\QQ}\dashrightarrow \Sc_4^+
\]
whose general fibre has dimension seven. The points represented by
smooth spin curves over $\QQ$ with an ineffective theta characteristic
and six distinct rational points of contact are Zariski dense in $\Sc_4^+$.
\end{theorem}

\begin{proof}
Put $S=\PP^1_{\QQ}\times\PP^1_{\QQ}$. We first describe the parameter
space, then prove dominance by varying the contact curve with the
canonical curve fixed.

Smooth graphs $\Gamma$ as in Lemma~\ref{lem:contact} form an open
subset of $|\OO_S(1,3)|=\PP^7$. Via the second projection their
reduced degree-six divisors are parametrized by the open set of
squarefree binary sextics in $\PP^6$. The restriction sequence
\[
 0\longrightarrow\OO_S(2,0)\longrightarrow\OO_S(3,3)
 \longrightarrow\OO_\Gamma(12)\longrightarrow0
\]
is exact, where the last degree is taken on $\Gamma\simeq\PP^1$.
Since $H^1(S,\OO_S(2,0))=0$, restriction on sections is surjective
with three-dimensional kernel. The inverse image of the line
$\langle N^2\rangle$ therefore has dimension four. These spaces form
a vector bundle over the open set of pairs $(\Gamma,[N])$: the
restriction maps have constant rank and the lines are obtained by squaring the tautological
line of sextics. Changing the representative of $(A,B)$ rescales
the restriction map and leaves the inverse image unchanged. Equivalently, on an affine
chart one solves a linear system for a lift of $N^2$ and adds an
arbitrary multiple of $s_0A-s_1B$ of bidegree $(2,0)$.

The resulting projective bundle is rational over $\QQ$ of dimension
$7+6+3=16$. The conditions $F|_\Gamma\ne0$ and $C=V(F)$ smooth define
a nonempty open subset $\mathcal P$. Indeed, the linear system has
base locus supported on $D$. Away from $D$ a general member is smooth
by Bertini. At each point of $D$ the normal derivative can be varied
by adding $(s_0A-s_1B)H$ with $H\in H^0(S,\OO_S(2,0))$, so a general
member is smooth there as well.

Consider $\pi\colon\mathcal P\to|\OO_S(3,3)|=\PP^{15}$, forgetting
$\Gamma$ and $[N]$. We compute the tangent space to a fibre at a
geometric point. For fixed $C$, a first-order deformation of $\Gamma$
has normal displacement
\[
 u\in H^0(\Gamma,N_{\Gamma/S})\simeq H^0(\PP^1,\OO(6)).
\]
Indeed the complete linear system gives all normal displacements since
$H^1(S,\OO_S)=0$. Write $F|_\Gamma=N^2$ after rescaling. A variation
of the restriction is tangent to the locus of squares if and only if
it vanishes on $D$: the affine tangent space at $N^2$ is
$N H^0(\PP^1,\OO(6))$ and the induced variation of $[N]$ is unique.
At $p\in D$ the differential $dF_p$ kills $T_p\Gamma$ by tangency and
is nonzero by smoothness of $C$. Thus its value on the displacement
vanishes exactly when $u(p)=0$. It follows that
\[
 T_{(\Gamma,[N],[F])}\pi^{-1}([F])
       \simeq H^0(\Gamma,N_{\Gamma/S}(-D))\simeq H^0(\PP^1,\OO).
\]
In particular the six contact conditions are independent at every such
triple. The differential of $\pi$ has rank $16-1=15$, proving dominance.

The divisor $D$ and the bundle $\OO_C(1,2)(-D)$ are defined over the
ground field of the triple. At the generic point the contact identity
and adjunction give the required square-root isomorphism. This defines
a rational map $\mathcal P\dashrightarrow\Sc_4^+$ over $\QQ$.
After base change to $\overline{\QQ}$ a general canonical genus-four
curve is a $(3,3)$ curve on a smooth quadric. Hence the composite with
the forgetful map to $\mathcal M_4$ is dominant. The forgetful map is
finite and $\Sc_4^+$ is geometrically irreducible of dimension nine
(see~\cite{Co}), so the spin map itself is dominant. Its general fibre
has dimension $16-9=7$.

Finally one may specify $N$ by six ordered distinct points of $\PP^1$.
This gives a dominant finite cover of the base of the projective bundle
and the pulled-back bundle is again rational over $\QQ$. Its rational
points are Zariski dense. Their images give the last assertion.
\end{proof}

\begin{remark}
Takagi and Zucconi proved that $\Sc_4^+$ is rational over $\C$ by a
construction on the quintic del Pezzo threefold~\cite{TZrat}.
Theorem~\ref{thm:unirational} gives an explicit parametrization over
$\QQ$ on a split quadric. It produces the curve, the spin bundle and
rational points at which to impose~\eqref{eq:S}. We make no assertion
of birationality over $\QQ$.
\end{remark}

\subsection{The example}
Put
\[
  A=t_0^3+t_0t_1^2+t_1^3,\qquad B=2t_0^3-t_0^2t_1+3t_1^3,\qquad
  N=t_0t_1(t_0^2-t_1^2)(t_0^2-4t_1^2),
\]
and let $F=\sum_{i,j=0}^3f_{ij}\,s_0^{3-i}s_1^{i}\,t_0^{3-j}t_1^{j}$ with
\[
  (f_{ij})=\begin{pmatrix}
-98309 & -84900 & -208691 & -125246 \\
133309 & 309691 & 470733 & 376320 \\
288236 & -704634 & -679360 & 124082 \\
-323236 & 491468 & 437220 & -377484
\end{pmatrix}.
\]
The form $F$ is the unique one, up to scalars, in the linear system of dimension three in the proof of Theorem~\ref{thm:unirational} whose zero
locus passes through the rational points
\[
  x_1=((1:1),(1:0)),\qquad x_2=((1:-1),(0:1)),\qquad x_3=((1:2),(1:1)).
\]
Indeed, none of these points lies on $\Gamma$ and their first
coordinates are distinct, so the three remaining coefficients are
determined by interpolation in $H^0(\OO(2,0))$.

\begin{lemma}\label{lem:example-curve} The chosen data have the following properties.
\begin{enumerate}
\item $\Res(A,B)=23$ and $F(B(t),A(t),t)=3\cdot23^3\cdot N(t)^2$.
\medskip
\item The curve $C=V(F)$ is smooth.
\medskip
\item The divisor $D$ consists of the six rational points
\[
\begin{gathered}
  ((3:1),(0:1)),\quad ((2:1),(1:0)),\quad ((4:3),(1:1)),\\
  ((0:1),(-1:1)),\quad ((15:11),(2:1)),\quad ((17:9),(-2:1)).
\end{gathered}
\]
\end{enumerate}
Consequently $\eta=\OO_C(1,2)(-D)$ is an ineffective theta characteristic and $(C,\eta)$ is an even
spin curve of genus four defined over $\mathbb{Q}$.
\end{lemma}

\begin{proof}
Items (1) and (3) are direct computations. For (2), the ideal generated by the four partial
derivatives of $F$ is the unit ideal in each of the four affine charts of $\PP^1\times\PP^1$, as
shown by Gr\"obner bases over $\QQ$. The final assertion follows from
Lemma~\ref{lem:contact}. The script \texttt{contact.py} verifies these
calculations and the reconstruction below.
\end{proof}

\subsection{The fibres of the Scorza correspondence}\label{sec:contact-fibres}
We compute the divisors $D_x$ without solving for the individual
points of the correspondence.

\begin{lemma}\label{lem:fibres}
Let $x\in C$.
\begin{enumerate}
\item If $x\notin\Gamma$, let $\ell_x$ be the line $\{s=s(x)\}$ and $r_x=\ell_x|_C-x$. Up to scalars
there is a unique form $G_x$ of bidegree $(2,2)$ vanishing on $D+r_x$, and $G_x|_C=D+r_x+D_x$.
\medskip
\item If $x\in D$, up to scalars there is a unique form $G_x$ of bidegree $(1,2)$ vanishing on $D-x$,
and $G_x|_C=(D-x)+D_x$.
\end{enumerate}
\end{lemma}

\begin{proof}
(1) We have $\OO_C(2,2)(-D-r_x)\simeq\OO_C(1,2)(-D)(x)=\eta(x)$. The restriction map
from $H^0(\OO(2,2))$ to $H^0(C,\OO_C(2,2))$ is an isomorphism since its kernel
$H^0(\OO(-1,-1))$ vanishes and both spaces have dimension nine.
Since $h^0(C,\eta(x))=1$, the forms vanishing on $D+r_x$ form a line and
the residual divisor of a nonzero one is the unique effective divisor $D_x$ in $|\eta(x)|$.

(2) The
same argument applies to $\OO_C(1,2)(-(D-x))\simeq\eta(x)$, using the isomorphism
$H^0(\OO(1,2))\simeq H^0(C,\OO_C(1,2))$ from the proof of Lemma~\ref{lem:contact}.
\end{proof}

Eliminating $s$, the $t$-coordinates of the points of $D_x$ are the roots of the binary quartic
\[
  R_x=\frac{\Res_s(F,G_x)}{N\,q_x}\quad\text{in case (1)},\qquad
  R_x=\frac{\Res_s(F,G_x)}{N/\lambda_x}\quad\text{in case (2)},
\]
where $\lambda_x$ vanishes at $t(x)$ and $q_x=F(s(x),t)/\lambda_x$.
Indeed, the resultant gives the pushforward of the intersection
divisor under the second projection. For the nine rational points
$x\in\{x_1,x_2,x_3\}\cup D$ the residual quartic $R_x(t,1)$ is
irreducible over $\QQ$, separable and coprime to the factor removed.
Each root therefore supports exactly one point of $D_x$.
In the chart $s_0=t_1=1$, a linear common factor in $s_1$ modulo
$R_x(t,1)$ gives $s_1=\sigma_x(t)$, where $t=t_0/t_1$.
It is obtained from a linear subresultant in case~(1) and from
$G_x$ itself in case~(2). In particular all nine fibres are reduced.

\subsection{Equations over \texorpdfstring{$\QQ$}{Q} for a contact fibre}
We use~\eqref{eq:comm} for the computation. We also give the equivalent
description by divided differences, which separates the two types of
mixed monomials in Lemma~\ref{lem:polar-conditions}.
For $g=4$ these are sixteen conditions for each $x$, involving the points of $D_x$, which are in
general defined over a number field. They can be imposed without leaving $\mathbb{Q}$. Let $R$ be the
monic normalization of $R_x(t,1)$, with roots $\xi_1,\dots,\xi_4$, and let $P(t)=(t,1,\sigma_x(t)t,\sigma_x(t))$,
so that $p_i$ is proportional to $P(\xi_i)$. With the divided differences
\[
  R^{[1]}(u,v)=\frac{R(v)-R(u)}{v-u},\qquad R^{[2]}(u,v,w)=\frac{R^{[1]}(u,w)-R^{[1]}(u,v)}{w-v},
\]
consider the $\mathbb{Q}$-algebras
\[
  A_2=\mathbb{Q}[u,v]/(R(u),R^{[1]}(u,v)),\qquad A_3=\mathbb{Q}[u,v,w]/(R(u),R^{[1]}(u,v),R^{[2]}(u,v,w)).
\]
Since $R$ is separable, evaluation at the ordered pairs $(\xi_i,\xi_j)$ with $i\ne j$, respectively at the
ordered triples of pairwise distinct roots, gives isomorphisms $A_2\otimes\C\simeq\C^{12}$ and
$A_3\otimes\C\simeq\C^{24}$. Hence the sixteen conditions of Lemma~\ref{lem:polar-conditions} are
equivalent to
\[
  \Phi_G(\omega(x),P(u),P(u),P(v))=0\ \text{ in }A_2,\qquad
  \Phi_G(\omega(x),P(u),P(v),P(w))=0\ \text{ in }A_3 .
\]
With the lexicographic order $w>v>u$, reduction modulo the Gr\"obner bases $\{R^{[1]},R\}$ and $\{R^{[2]},R^{[1]},R\}$, with
leading monomials $v^3,u^4$ and $w^2,v^3,u^4$, respectively, gives a rational linear system for the coefficients of $G$.

\subsection{The Scorza quartic of the example}
Let $F_0$ be the primitive integral quartic form whose coefficients are listed in
Table~\ref{tab:F0}.

\begin{table}[ht]
\centering
{\footnotesize
\begin{tabular}{@{}l@{\quad}r@{\qquad\qquad}l@{\quad}r@{}}
\toprule
$X_0^4$ & $4\,137\,828\,565\,311\,998\,649$ & $X_0X_2X_3^2$ & $-39\,968\,913\,703\,243\,382\,688$ \\
$X_0^3X_1$ & $10\,312\,339\,891\,413\,713\,224$ & $X_0X_3^3$ & $-14\,939\,179\,278\,106\,348\,960$ \\
$X_0^3X_2$ & $-16\,838\,810\,367\,507\,371\,808$ & $X_1^4$ & $790\,911\,429\,649\,839\,688$ \\
$X_0^3X_3$ & $-10\,791\,835\,899\,248\,186\,552$ & $X_1^3X_2$ & $-13\,052\,873\,552\,897\,028\,640$ \\
$X_0^2X_1^2$ & $17\,128\,749\,261\,470\,273\,832$ & $X_1^3X_3$ & $-3\,335\,743\,803\,341\,299\,296$ \\
$X_0^2X_1X_2$ & $-31\,547\,053\,703\,784\,274\,656$ & $X_1^2X_2^2$ & $17\,424\,937\,875\,492\,481\,728$ \\
$X_0^2X_1X_3$ & $-35\,267\,676\,783\,351\,565\,872$ & $X_1^2X_2X_3$ & $40\,078\,246\,486\,232\,931\,360$ \\
$X_0^2X_2^2$ & $25\,795\,411\,647\,168\,559\,176$ & $X_1^2X_3^2$ & $5\,101\,945\,236\,000\,459\,312$ \\
$X_0^2X_2X_3$ & $33\,350\,813\,292\,465\,293\,088$ & $X_1X_2^3$ & $-11\,455\,727\,746\,233\,327\,008$ \\
$X_0^2X_3^2$ & $18\,609\,476\,480\,234\,194\,728$ & $X_1X_2^2X_3$ & $-37\,847\,039\,358\,893\,340\,288$ \\
$X_0X_1^3$ & $12\,991\,389\,077\,692\,822\,880$ & $X_1X_2X_3^2$ & $-42\,691\,314\,794\,744\,822\,880$ \\
$X_0X_1^2X_2$ & $-34\,606\,545\,566\,554\,464\,672$ & $X_1X_3^3$ & $-5\,012\,648\,149\,288\,389\,984$ \\
$X_0X_1^2X_3$ & $-39\,716\,716\,637\,810\,673\,120$ & $X_2^4$ & $4\,854\,363\,118\,237\,301\,184$ \\
$X_0X_1X_2^2$ & $31\,967\,584\,033\,084\,032\,288$ & $X_2^3X_3$ & $13\,751\,926\,648\,635\,829\,984$ \\
$X_0X_1X_2X_3$ & $71\,681\,013\,786\,715\,326\,912$ & $X_2^2X_3^2$ & $22\,453\,072\,418\,383\,154\,112$ \\
$X_0X_1X_3^2$ & $41\,069\,952\,261\,264\,636\,960$ & $X_2X_3^3$ & $16\,520\,974\,700\,156\,394\,080$ \\
$X_0X_2^3$ & $-17\,808\,112\,805\,216\,036\,832$ & $X_3^4$ & $1\,883\,625\,407\,826\,881\,608$ \\
$X_0X_2^2X_3$ & $-36\,425\,396\,318\,198\,560\,224$ &  &  \\
\bottomrule
\end{tabular}}
\caption{The coefficients of the Scorza quartic $F_0$ of the example in the canonical coordinates
$X_0,\dots,X_3$.}\label{tab:F0}
\end{table}

\begin{theorem}\label{thm:example}
Let $(C,\eta)$ be the even spin curve of Lemma~\ref{lem:example-curve}.
\begin{enumerate}
\item The solution space of~\eqref{eq:S} is the line spanned by $F_0$. Hence the Scorza
quartic $F(C,\eta)$ is defined and both $F(C,\eta)$ and the theta quartic $Q_\eta$ are proportional
to $F_0$.
\medskip
\item The quartic surface $X=V(F_0)\subset\PP^3$ is smooth. Among odd primes below $100$, this integral model has smooth reduction at
$7$, $11$, $13$, $17$, $19$, $41$, $43$, $47$, $53$, $59$, $61$, $79$, $83$, $89$, $97$
and singular reduction at $3$, $5$, $23$, $29$, $31$, $37$, $67$, $71$, $73$.
\medskip
\item $(C,\eta)\in N_4^{\sm}$, that is the theta quartic of $(C,\eta)$ is nonsingular.
\end{enumerate}
\end{theorem}

\begin{proof}
(1) Set $x_4=((3:1),(0:1))\in D$. In the order $x_1,x_2,x_3,x_4$
we apply~\eqref{eq:comm} using the coordinates $P(t)$ above. For each
point there are four matrix equations of size four, giving $64$ scalar
rows before elimination. Over $\QQ$ the successive ranks are
\[
 16,\qquad 29,\qquad 33,\qquad 34 .
\]
Thus the $256\times35$ matrix for these four fibres has one-dimensional
kernel. Its primitive integral generator, with positive coefficient of
$X_0^4$, is $F_0$. Adding the other five points of $D$ gives a
$576\times35$ matrix of the same rank. These are exact checks for the
specified points, independent of any generality assumption in
Theorem~\ref{thm:sampling}. Since $Q_\eta$ is a nonzero solution of the
full system by Proposition~\ref{prop:polar-property}, the asserted
identification follows.

(2) Let $S_d$ denote the space of forms of degree $d$ in $X_0,\dots,X_3$. The degree-nine part of the
Jacobian ideal of $F_0$ is the image of the map
\[
  S_6^{\oplus4}\to S_9,\qquad (a_0,\dots,a_3)\mapsto\textstyle\sum_ia_i\,\partial F_0/\partial X_i ,
\]
whose matrix has size $220\times336$. This matrix has rank $220$ modulo $7$, hence over $\mathbb{Q}$.
So the Jacobian ideal contains all forms of degree nine, the partial derivatives of $F_0$ have no
common zero and $X$ is smooth by the Euler relation. For an odd prime $p$, the reduction $X_p$ is
smooth if and only if the same matrix has rank $220$ modulo $p$.
Indeed, when the four cubics have no common projective zero they form
a regular sequence and the Hilbert series of the quotient is
$(1+t+t^2)^4$. Equivalently one can test that the affine Jacobian
ideal has dimension zero, as in \texttt{contact.py}.

(3) This follows from (1) and (2).
\end{proof}

\begin{corollary}\label{cor:smooth4}
The Scorza surface of a general even spin curve of genus four is smooth.
\end{corollary}
\begin{proof}
The example of Theorem~\ref{thm:example} has smooth theta quartic and
all nine fibres computed in Section~\ref{sec:contact-fibres} are reduced.
Apply Lemma~\ref{lem:open}.
\end{proof}

\pagebreak[3]
\subsection{Geometric Picard number and the very general spin curve}
\begin{theorem}\label{thm:example-picard}
The surface $X=V(F_0)$ is a K3 surface over $\QQ$ with
$\NS(X_{\overline{\QQ}})=\Z H$, where $H$ is the hyperplane class and $H^2=4$.
\end{theorem}

\begin{proof}
A smooth quartic surface is a K3 surface. By Theorem~\ref{thm:example}(2), $X$ has good reduction at $p=17$ and $p=19$. For such $p$,
specialization gives an injection $\NS(X_{\overline{\mathbb{Q}}})\hookrightarrow\NS(X_{\overline{\F}_p})$
compatible with the intersection forms~\cite[Proposition~2.2]{vL}.
For $\ell\ne p$, let $P_p(z)$ be the characteristic polynomial of
$p^{-1}\operatorname{Frob}_p$, with $\operatorname{Frob}_p$ denoting geometric Frobenius, on
primitive $H^2_{\mathrm{\acute{e}t}}(X_{\overline{\F}_p},\mathbb{Q}_\ell)$. The computation by
controlled reduction~\cite{Costa}, with the Frobenius polynomials
and verification script supplied in the directory \texttt{contact}, gives
\[
  P_{17}(z)=(z+1)\,R_{17}(z),\qquad P_{19}(z)=(z-1)\,R_{19}(z).
\]
Writing $pR_p(z)=\sum_{j=0}^{20}a_jz^j$, the coefficients are integral and reciprocal, $a_{20-j}=a_j$;
in ascending order the first eleven are
\[
\begin{array}{c|rrrrrrrrrrr}
  p&a_0&a_1&a_2&a_3&a_4&a_5&a_6&a_7&a_8&a_9&a_{10}\\\hline
  17&17&-40&34&-6&2&-12&10&-13&24&-8&-8\\
  19&19&-2&-2&-2&-3&8&2&-15&-4&1&5
\end{array}
\]
Both $R_{17}$ and $R_{19}$ are irreducible over $\mathbb{Q}$ by exact factorization and their monic
coefficients of degree $19$, namely $-40/17$ and $-2/19$, are not integral. Hence no root of $R_p$
is a root of unity. On the full $H^2$ the hyperplane class contributes the further factor $z-1$. By
the Tate conjecture for K3 surfaces in odd characteristic~\cite{MPera}, both geometric reductions
have Picard number two. The extra divisor class has normalized eigenvalue $-1$ for $p=17$ and $1$
for $p=19$, so all of $\NS(X_{\overline{\F}_p})$ is defined over $\F_q$ with $q=17^2$, respectively
$q=19$.

We can now apply the Artin--Tate formula over $\F_q$ in the form used in~\cite{EJ}. The Brauer group has square
order, the geometric N\'eron--Severi group is torsion free and the sign for rank two is negative.
If $\beta$ runs through the roots of $R_p$, the remaining cohomology contributes
$\prod_\beta(1-\beta^2)=R_{17}(1)R_{17}(-1)$ for $p=17$ and $\prod_\beta(1-\beta)=R_{19}(1)$ for
$p=19$. Thus, in $\mathbb{Q}^\times/\mathbb{Q}^{\times2}$,
\begin{gather*}
  \operatorname{disc}\NS(X_{\overline{\F}_{17}})\equiv-17^2R_{17}(1)R_{17}(-1)=-2592\equiv-2,\\
  \operatorname{disc}\NS(X_{\overline{\F}_{19}})\equiv-19\,R_{19}(1)=-9\equiv-1 .
\end{gather*}
The point counts in the table were checked independently by direct
enumeration over the two finite fields at each prime.
\begin{center}\small
\begin{tabular}{@{}rrrrrr@{}}
\toprule
$p$&$\#X_p(\F_p)$&$\#X_p(\F_{p^2})$&$R_p(1)$&$R_p(-1)$&discriminant class\\\midrule
17&330&84544&$8/17$&$324/17$&$-2$\\
19&402&131124&$9/19$&$49/19$&$-1$\\
\bottomrule
\end{tabular}
\end{center}
By the two-prime argument of van Luijk~\cite[Remark~3.2]{vL},
if $\rho(X_{\overline{\QQ}})=2$, both specialization maps would have
finite index and the two discriminants would have the same square class
as $\operatorname{disc}\NS(X_{\overline{\QQ}})$. The classes $-2$ and $-1$
are distinct, so $\rho(X_{\overline{\QQ}})=1$. Finally, if $H=mL$ with
$m>0$, then $4=m^2L^2$ with $L^2$ even and positive. Thus $m=1$.
\end{proof}

\begin{corollary}\label{cor:general-picard}
The Scorza quartic surface of a very general even spin curve of genus four is a smooth K3 surface
with Picard number one.
\end{corollary}

\begin{proof}
Over the stack of ineffective spin curves above $N_4^{\sm}$ the
theta quartics define a smooth algebraic family of polarized K3 surfaces
by~\cite[Proposition~1.5]{CR}. The associated moduli map to the coarse
space of degree-four polarized K3 surfaces descends to $N_4^{\sm}$.
The locus of Picard number at least two in the latter K3 moduli space
is a countable union of closed Noether--Lefschetz loci~\cite{MaPa}.
Theorems~\ref{thm:example} and~\ref{thm:example-picard} exhibit a
point outside all their inverse images since the geometric Picard
number is unchanged on extending algebraically closed fields from
$\overline{\QQ}$ to $\C$. Thus each inverse image is proper.
On the dense open set constructed in the proof of
Corollary~\ref{cor:smooth4}, the theta quartic is the Scorza
quartic. Removing the countably many proper closed loci just described
proves the assertion.
\end{proof}

\section{The secant construction in genera four to seven}\label{sec:trig}

Takagi and Zucconi associate a trigonal spin curve to a general
rational curve of degree $d\ge6$ on the quintic del Pezzo threefold
$B\subset\PP^6$~\cite{TZlines,TZspin}. In the plane of lines on $B$,
the lines meeting the rational curve trace a curve of degree $d$.
Its normalization has genus $d-2$ and carries a trigonal pencil $T$.
If $h$ is the pullback of a line in the plane, their theta characteristic
is $h-T$~\cite[\S\S1.3 and 3.1, Proposition~3.1.2]{TZspin}.

We realize this plane as the plane of secants of a rational space
quartic. A single quartic and four twisted cubics then give all our
examples. We check the hypotheses needed to recover the spin curve
and its correspondence for each cubic individually. In particular,
we will not need a generality assumption on its image in $B$.

\subsection{The plane of lines on the quintic del Pezzo threefold}\label{sec:P3}
Let $D\subset\PP^3$ be a smooth rational quartic of type $(1,3)$ on
a smooth quadric $Q$. This quadric is unique, since a second quadric
would cut out a divisor of type $(2,2)$ containing $D$. Denote by
$\ell_a$ the line spanned by a length-two divisor $a$ on $D$, allowing
a tangent when $a$ is nonreduced. We call $\ell_a$ a proper bisecant
if $\ell_a\cap D=a$ as schemes. The other lines $\ell_a$ belong to the
ruling of trisecants on $Q$.

\begin{lemma}\label{lem:link}
The cubics through $D$ define a birational map from $\p^3$ to a smooth quintic
del Pezzo threefold $B\subset\PP^6$. The two projections of its graph
are
\[
  \PP^3 \ \xleftarrow{\ \pi\ }\ X=\Bl_D\PP^3
  \ \xrightarrow{\ \psi\ }\ B .
\]
The morphism $\psi$ is the blow-up of a smooth conic $A\subset B$,
with exceptional divisor the strict transform of $Q$. The inverse
rational map $B\dasharrow\p^3$ is projection from $\langle A\rangle$.

The assignment $a\mapsto\psi(\widetilde{\ell}_a)$ on proper bisecants
identifies their parameter space with the open set of lines disjoint
from $A$. It extends to an isomorphism
$\Sym^2D\simeq F_1(B)$ with the Hilbert scheme of lines on $B$.
For a trisecant, the extended map sends $a$ to the image of the
exceptional fibre of $\pi$ over the point residual to $a$ in
$\ell_a\cap D$.
\end{lemma}

\begin{proof}
Write $H=\pi^*\OO_{\PP^3}(1)$, $F=\pi^{-1}(D)$ and $L=3H-F$.
If $q=0$ defines $Q$, restriction gives
\[
 0\longrightarrow\OO_{\PP^3}(1)\xrightarrow{\cdot q}
 \mathcal I_D(3)\longrightarrow\OO_Q(2,0)\longrightarrow0 .
\]
Thus $|L|$ is base point free of dimension six. Write $x_{ij}=a_i b_j$
in Segre coordinates on $Q$ and let $f$ cut out $D$ there. Along with
the four $q x_{ij}$ choose cubics $y_0,y_1,y_2$ lifting
$f a_0^2,f a_0a_1,f a_1^2$. The strict transform $Q'=2H-F$ is
isomorphic to $Q$ and $L|_{Q'}=\OO_Q(2,0)$. Hence $Q'$ maps onto a
conic $A$, contracting the trisecant ruling. Off $Q'$ the first four
coordinates recover $\pi$. Since $X$ is the graph of the cubic system,
$\psi$ is an isomorphism there onto the complement of the plane
$z_{ij}=0$, where $z_{ij}$ denotes the coordinate given by $q x_{ij}$.

We check smoothness of the image $B$ along $A$. The relations
$x_{1j}y_0-x_{0j}y_1=q r_j(x)$ give two quadrics on $B$,
\[
 z_{1j}y_0-z_{0j}y_1=r_j(z),\qquad j=0,1 .
\]
Also $y_0y_2-y_1^2=q r(x)$, with $r$ a quartic vanishing on $D$.
Indeed, the left hand side vanishes to order at least two on $D$,
whereas $q$ has order one. Restricting to $Q$ and using the surjection
$H^0(\OO_Q(1,1))\otimes H^0(\OO_Q(2,0))\to H^0(\OO_Q(3,1))$
gives $r=\sum_i l_i(x)y_i+q r_2(x)$ with $l_i$ linear and $r_2$
quadratic. Consequently
\[
 y_0y_2-y_1^2=\sum_i l_i(z)y_i+r_2(z).
\]
At points of $A$ with $y_0\ne0$ these three equations have independent
differentials. Interchanging the two indices on the first factor of
$Q$ treats the chart $y_2\ne0$. Moreover the $z_{ij}$ generate the ideal
of $A$ on $B$. The same graph, viewed from $B$, is therefore the blow-up
of $A$. Now
\[
 L^3=27-9\cdot4+14=5,\qquad -K_X=4H-F=2L-Q'.
\]
Here $\deg N_{D/\PP^3}=14$. The blow-up formula gives $-K_B=2\OO_B(1)$
in additive notation, and $L,Q'$ form a basis of $\Pic X$.
This proves the assertion about $B$.

A proper bisecant has strict transform of $L$-degree one disjoint
from $Q'$. Conversely, $H=L-Q'$ shows that a line disjoint from $A$
projects to a line meeting $D$ in length two. A line meeting $A$
meets it in length one, since $B\cap\langle A\rangle=A$ scheme-theoretically.
Its strict transform has $H$-degree zero and hence is a fibre of $F\to D$.

For clarity, consider the extension across a trisecant. In a family of
lines $\ell_a$ divide the seven restricted cubics by the quadratic
cutting out the marked pair $a$. Locally this gives seven linear
forms on $\ell_a$. The first four are $\lambda x_{ij}$, where
$\lambda$ is the quotient of $q|_{\ell_a}$ by the same quadratic.
When $\lambda=0$ the last three forms are proportional to a nonzero
linear form vanishing at the residual point $p$ of the trisecant.
In a neighbourhood of this pair choose one of the last three forms
as a coordinate on the line. In the corresponding matrix of size
$7\times2$, the column obtained by evaluation at the zero of this
form vanishes along $\lambda=0$. In fact it is divisible by $\lambda$:
the divisor $\lambda=0$ is reduced, as we explain below. After division
its first four entries give $p$, whereas the other column maps to $A$.
The resulting rank-two matrix thus extends the map to the Grassmannian
and the limiting line projects to $p$.

Indeed, the equation of this divisor is the polarization of $q$ at
$D(s),D(t)$ divided by $(s-t)^2$. In homogeneous parameters it has
bidegree $(2,2)$ after division by the square of the diagonal equation,
so it gives a conic on $\Sym^2D$. Its support is the image of $D$
by the map sending $p$ to the residual pair in its ruling fibre.
This support meets the line of pairs containing a general point of $D$
in two distinct points. Hence the conic is reduced. Each $p$ occurs
exactly once as a residual point, so the extension is bijective.
Finally $N_{\ell/B}$ has degree zero and embeds in $\OO_\ell(1)^5$.
Its two summands have degrees at least $-1$, so $F_1(B)$ is smooth.
The proper bijective morphism is therefore an isomorphism in
characteristic zero.
\end{proof}

If a smooth rational curve $E\not\subset Q$ has degree $e$ and
$\operatorname{length}(D\cap E)=k$, its strict transform maps
birationally to a curve of degree $d=3e-k$. Smoothness of the image
requires a check along $A$. It suffices that the strict transform meet
$Q'$ transversely in points on distinct contracted fibres. Indeed, the
map is then injective and its differential is nonzero also at these
points. We will verify this condition for the four cubics below.

\subsection{The Chow form in the secant plane}\label{sec:chow}
Fix the rational quartic in $\PP^3$ parametrized by
\[
  D(s)=(7s^4-1:7s^3-2:7s^2-3:7s-5),\qquad D(\infty)=(1:0:0:0).
\]
This is the projection of the rational normal quartic from
$(1:2:3:5:7)$. The Hankel matrix with rows $(1,2,3)$, $(2,3,5)$,
$(3,5,7)$ has determinant one. Points on a secant or tangent to the
rational normal quartic have Hankel rank at most two by writing them
as a sum or a limit of two rank-one tensors. The projection therefore embeds the curve.
The quadric containing $D$ has equation
\[
 q=-4x_0x_2+x_0x_3+4x_1^2-x_1x_2-4x_1x_3+3x_2^2-x_2x_3+x_3^2=0 .
\]
Its Hessian has determinant $49$. Since $D$ is smooth and rational of
degree four, its bidegree is $(1,3)$ up to interchanging the rulings.

Write $a=(u:v:w)$ for the binary quadratic $wX^2-uXY+vY^2$. The
Pl\"ucker coordinates of $\ell_a$ are the homogenizations to degree
three of
\[
 Q_{ij}(a)=\frac{D_i(s)D_j(t)-D_j(s)D_i(t)}{s-t},
 \qquad (u,v)=(s+t,st),\quad w=1.
\]
Dividing by the diagonal equation gives the tangent line at a double
root. Since $D$ is embedded, the six cubics have no common zero.
We denote by $Q(a)$ the skew matrix with these upper triangular
entries. The conic of trisecant pairs in Lemma~\ref{lem:link} is
\[
 \Gamma_D=V(u^2+uv-4v^2+uw-4vw-w^2).
\]

The Chow form of an integral space curve $E$ of degree $e$ cuts out
the lines meeting $E$ and has Pl\"ucker degree $e$. Its pullback,
provided it is nonzero, has degree $3e$. A common point $D(s_0)\in E$
contributes the line of pairs containing $s_0$,
\[
 \Lambda_{s_0}=V(v-s_0u+s_0^2w),\qquad \Lambda_\infty=V(w).
\]
To obtain the moving part we must determine the multiplicity of each
such line.

For a twisted cubic $E(t)=M_E(t^3,t^2,t,1)^{\mathsf t}$ the same small
matrix gives both the Chow form and the scheme of common secants.
Set $r=M_E^{-1}Q(a)M_E^{-\mathsf t}$ and
\begin{equation}\label{eq:chow}
 K_E(a)=
 \begin{pmatrix}
 r_{01}&r_{02}&r_{12}\\
 r_{02}&r_{03}+r_{12}&r_{13}\\
 r_{12}&r_{13}&r_{23}
 \end{pmatrix}.
\end{equation}
The incidence equation is $\det K_E(a)=0$. Indeed, if the line
in standard coordinates passes through $(t^3:t^2:t:1)$, the vector
$(1,-t,t^2)^{\mathsf t}$ belongs to the kernel. The determinant is
not identically zero on the Grassmannian, as one sees on the line
spanned by the second and third coordinate points. It therefore
equals the irreducible cubic Chow form up to scale.
The rank-one locus parametrizes the secants of $E$, including
tangents. In fact, for the pair with sum $\alpha$ and product $\beta$
on the standard cubic, the matrix is proportional to the outer product
of $(\beta,\alpha,1)^{\mathsf t}$ with itself. This is the Veronese
surface in the six independent entries of a symmetric matrix, defined
scheme-theoretically by its $2\times2$ minors.

\subsection{Four nodal plane curves over \texorpdfstring{$\QQ$}{Q}}\label{sec:nodes}
Choose the columns of the matrices $M_g$ from the vectors below, written as rows.
\[
\begin{array}{ll}
 A_0^{\mathsf t}=(-1,-2,-3,-5),& A_1^{\mathsf t}=(6,5,4,2),\\
 U^{\mathsf t}=(1,3,-2,1),& V^{\mathsf t}=(2,-1,3,2),\\
 P^{\mathsf t}=(2,-1,1,3),& R^{\mathsf t}=(1,3,-2,2),\\
 W^{\mathsf t}=(0,-15,5,-10).&
\end{array}
\]
Put $E_g(t)=M_g(t^3,t^2,t,1)^{\mathsf t}$, $k=7-g$ and
$K_g=K_{E_g}$. The vectors $A_0,A_1$ represent $D(0)$ and
$D(1)$. The column $W$ ensures that $E_4(1)=D(-1)$.
\begin{equation}\label{eq:models}
\begin{array}{c c c l c c}
\toprule
g&M_g&k& f_g& d&\delta\\
\midrule
4&(A_0,U,W,A_1)&3&v(u-v-w)(u+v+w)&6&6\\
5&(A_0,U,V,A_1)&2&v(u-v-w)&7&10\\
6&(A_0,U,V,R)&1&v&8&15\\
7&(P,U,V,R)&0&1&9&21\\
\bottomrule
\end{array}
\end{equation}

\begin{proposition}\label{prop:models}
For each row of~\eqref{eq:models}, $D\cap E_g$ consists of $k$ reduced
points and $E_g$ maps to a smooth rational curve of degree $d$ on $B$.
The equation $\det K_g=f_g\,l_g$ defines, after removal of the simple
fixed factors, a geometrically integral plane curve $L_g=V(l_g)$ of
degree $d=g+2$. Its only singularities are $\delta=\binom{g}{2}$
ordinary nodes. They parametrize the common bisecants for which the
marked pair on $D$ avoids $D\cap E_g$. The normalization $C_g$ is a
nonhyperelliptic curve of genus $g$ and the point of intersection with
$E_g$ induces a morphism $\tau:C_g\to E_g\simeq\PP^1$ of degree three.
\end{proposition}

\begin{proof}
We first explain the count of common secants. Denote by $S_D,S_E$
the two secant surfaces in $\mathbb G(1,3)$, where $E=E_g$.
Their parametrizations are generically one-to-one and have degrees
three and two in the plane parameters. Their Pl\"ucker degrees are
therefore nine and four. A general plane in $\PP^3$ contains six
secants of $D$ and three of $E$, obtained by pairing the points of
its plane sections. In the Schubert basis of lines through a point
and lines in a plane, the classes are consequently $(3,6)$ and
$(1,3)$. Their intersection number is
\[
 (3\sigma_2+6\sigma_{1,1})(\sigma_2+3\sigma_{1,1})=21 .
\]
Projection from a point $p\in D\cap E$ maps $D$ to a plane cubic
and $E$ to a conic. By B\'ezout there are six common directions
counted with multiplicity. Of these, $k-1$ join $p$ to the other
shared points. Thus, if the
intersections are transverse and the chords are counted just once, the
expected residual number is
\[
 21-k(7-k)-\binom{k}{2}=21-6k+\binom{k}{2}=\binom{g}{2}.
\]

The following scheme calculations establish the count and the
singularity assertions for these particular cubics. They are performed
over $\QQ$ in \texttt{secants/geometry.m2}. Restricting the three
quadrics of $E_g$ to $D$ gives the first $k$ parameters in the list
$0,1,-1$, each with multiplicity one. The binary sextic $q|_{E_g}$ is
squarefree. Exact division by $f_g$ gives an irreducible polynomial
$l_g$ over $\QQ$ of degree $9-k$. In particular the indicated fixed
lines have multiplicity one.

Let $J_g$ be the ideal of the $2\times2$ minors of $K_g$ and $N_g'$
the ideal of the partial derivatives of $l_g$. All schemes in this
calculation are projective. We obtain the following checks.
\begin{enumerate}
\item $V(J_g)$ is reduced of length $21$ and avoids $\Gamma_D$.
Neither marked pair has a double point, as can be checked by the
nonvanishing of $u^2-4vw$ and $r_{03}-3r_{12}$ on $V(J_g)$.
Each fixed line contains six points of $V(J_g)$. Two fixed lines
meet at the pair joining their two common points of $D$ and $E_g$,
and no three fixed lines are concurrent.
\item With saturation by the irrelevant ideal denoted by a superscript
$\mathrm{sat}$, the ideal comparison is
\[
 (N_g')^{\mathrm{sat}}=(J_g:f_g^\infty)^{\mathrm{sat}}.
\]
The projective singular scheme has length $\delta$, is disjoint from
$V(f_g)$ and has Hessian rank two everywhere. For the last check one
adds the $2\times2$ minors of the Hessian to $N_g'$ and obtains empty
projective support. Euler's identity gives the radial kernel. The
quadratic tangent cone at each singularity therefore consists of two
distinct lines.
\end{enumerate}
These tests also justify smoothness of the image of $E_g$ on $B$.
Its strict transform meets $Q'$ at the $6-k$ remaining points of
$Q\cap E_g$, transversely. Two on one contracted fibre would give a
trisecant pair in $V(J_g)\cap\Gamma_D$, which is empty. The degree
is $9-k$ by Lemma~\ref{lem:link} and the calculation following it.

If $L_g$ split geometrically into $m>1$ conjugate components, their
degrees would all be $d/m$. By B\'ezout, pairwise intersections alone
would give $d^2(m-1)/(2m)$ nodes. For $d=6,7,8,9$ the smallest possible
values are $9,21,16,27$, respectively, each greater than $\delta$.
Thus $L_g$ is geometrically integral and the genus formula gives
$(d-1)(d-2)/2-\delta=g$.

Finally consider the incidence of $a\in L_g$ with $E_g(t)\in\ell_a$.
Its equations are
\[
 E_{g,i}(t)Q_{jl}(a)-E_{g,j}(t)Q_{il}(a)+E_{g,l}(t)Q_{ij}(a)=0,
 \qquad 0\le i<j<l\le3.
\]
The projection to $L_g$ is finite and surjective. Away from the common
secants the intersection with $E_g$ has length one since any
length-two subscheme would put $a$ in $V(J_g)$. The projection is an
isomorphism there: its algebra is generated by the unit by Nakayama's
lemma and the base is reduced. Thus $t$ defines a rational map which
extends to $C_g$. In the reconstruction scripts we specialize the four
incidence equations to $t=2$. In each case they cut out three reduced
points on the smooth part of $L_g$, representing proper bisecants with
distinct endpoints. Each meets $E_g$ in length one, checked by the
greatest common divisor in $t$ and a separate test at infinity.
The graph of $\tau$ maps into the incidence by closedness.
Over a neighbourhood of each of the three points in $L_g$, both
the normalization and the incidence projection are isomorphisms. Thus the three
reduced points give the entire scheme-theoretic fibre of $\tau$,
so $\deg\tau=3$. A degree-two map
to $\PP^1$ would give, together with $\tau$, a birational map to a
curve of bidegree $(2,3)$ of arithmetic genus two. This excludes
hyperellipticity.
\end{proof}

We can now identify the plane model intrinsically on $B$.
Let $Y_g=\psi(\widetilde E_g)$ and let $\mathcal U\to F_1(B)$ be the
universal line. Under Lemma~\ref{lem:link} the incidence of lines
meeting $Y_g$ has image $L_g$ and its normalization is $C_g$.

Indeed, the inverse image of $Y_g$ under $\mathcal U\to B$ is locally
cut out by two equations in the smooth threefold $\mathcal U$ so it
has no isolated points. It is finite over its image in the plane
since $Y_g$ contains no line. Away from the fixed lines and
$\Gamma_D$, intersection with $Y_g$ is precisely intersection with
$E_g$ off $Q$. This gives the open part of $L_g$ with its incidence
map. Only finitely many further lines can occur over the excluded
loci. For a proper bisecant through $p\in D\cap E_g$, meeting the strict
transform of $E_g$ over $p$ requires the same normal direction to $D$.
The bisecant must then lie in the plane spanned by $T_pD$ and $T_pE_g$,
which cuts $D$ in a finite scheme. Away from $p$ the bisecant could
only meet $E_g$ again along a common secant and there are finitely many.
For a pair on $\Gamma_D$ the corresponding line is the image of an
exceptional fibre over a point of $D$. It can meet $Y_g$ off $A$ only
over $D\cap E_g$. Over each point of $Y_g\cap A$ there are at most
three such lines, one for each point of $D$ on the contracted ruling.
This proves the assertion by closure since the incidence is
generically one-to-one over $L_g$. In particular the nodes parametrize
bisecants of $Y_g$ on $B$ and the morphism to $Y_g\simeq E_g$ on
the normalization is $\tau$.

\subsection{Recovering the Scorza correspondence}\label{sec:residual}
Fix one row of~\eqref{eq:models} and suppress the subscript $g$.
Let $\nu:C\to L$ be the normalization, $h=\nu^*\OO_L(1)$ and
$T=\tau^*\OO_{\PP^1}(1)$. We write $a$ for a point of $C$ and also
for its image in the secant plane when evaluating a polynomial.
Normalize the Pl\"ucker incidence pairing $\Omega$ by the exterior
product in the order $0,1,2,3$. Direct expansion gives
\begin{equation}\label{eq:res-bilin}
  \Omega(Q(a),Q(b))=343\,\operatorname{Res}(a,b)\,a^{\mathsf{t}}
  \begin{pmatrix}3&-5&-2\\-5&7&3\\-2&3&1\end{pmatrix}b.
\end{equation}
Here the resultant uses the binary quadratics just specified. For
example, with $a=(u_a:v_a:1)$ it equals
$v^2-u_auv+(u_a^2-2v_a)vw+v_au^2-u_av_auw+v_a^2w^2$ as a polynomial
in $b=(u:v:w)$. Thus $R_a(b)=a^{\mathsf{t}}Mb=0$, where $M$ is the
matrix in~\eqref{eq:res-bilin}, is the residual incidence line.
Its coefficient vector is nonzero for every $a$ since $\det M=1$.

\begin{lemma}\label{lem:trig-inc}
For each of the four curves of Proposition~\ref{prop:models}, put
$\eta=h-T$ in additive notation. Then $2\eta\sim K_C$ and for every
$a\in C$ the divisor
\[
  I(a)=\nu^*(R_a|_L)-\bigl(\tau^*(\tau(a))-a\bigr)
\]
is effective of degree $g$. If for one $a\in C$ this divisor spans the
canonical space, then $h^0(C,\eta)=0$ and $I(x)=D_x$ for every $x\in C$.
\end{lemma}

\begin{proof}
On $C\times C$ let $S$ be the divisor of the bilinear factor and set
$J=(\tau\times\tau)^*\Delta_{\PP^1}-\Delta_C$. By separability,
$J$ is generically reduced and each component dominates $C$.
The three secants of a general fibre are distinct proper bisecants,
as verified at $t=2$ in Proposition~\ref{prop:models}. They pass
through the same point of $E$ outside $D$. Two distinct such lines
cannot share an endpoint on $D$. Thus the resultant in
\eqref{eq:res-bilin} is nonzero at the general point of each component
of $J$, whereas the incidence pairing vanishes. Hence $J\le S$. The
effective divisor $I=S-J$ satisfies
\[
  \OO(I)=p_1^*\eta\otimes p_2^*\eta\otimes\OO(\Delta_C).
\]
No diagonal component occurs in $S$ since the integral plane curve $L$
has degree greater than two and $a^{\mathsf{t}}Ma$ is a nonzero conic.
Since $\OO(\Delta_C)|_{\Delta_C}\simeq K_C^{-1}$, the restriction
of $I$ to the diagonal is effective of class $2\eta-K_C$ and degree
zero. It is empty, so $2\eta\sim K_C$ and $I$ misses the diagonal. The lines $R_a$ contain no component of
$L$, so restriction to each fibre gives precisely the effective
divisor $I(a)\sim\eta+a$ of degree $g$ in the statement.
If $I(a)$ spans the canonical space for one $a$, then
$h^0(K_C-I(a))=0$ and Riemann--Roch gives $h^0(I(a))=1$.
A nonzero section of $\eta$ would yield a divisor in $|\eta(a)|$ containing $a$, contrary to $a\notin I(a)$ and uniqueness.
It follows that $h^0(\eta)=0$. Now $h^0(\eta+x)=1$ at every $x$,
so the effective fibre divisors of $I$ are those of $I_\eta$.
\end{proof}

For the computations we use the adjoints of degree $d-3$ through
the nodes of $L$. By plane adjunction they give the canonical series
on $C$. Over the residue field of a sampled point $a$ we restrict
$l_g$ to $R_a$. We check that the resulting binary form has $g+2$
simple roots. For these samples $a\notin R_a$. The incidence equations
at $\tau(a)$ cut out on $R_a$ precisely the two other points of the
trigonal fibre. Dividing by their
quadratic factor gives the degree-$g$ polynomial of $I(a)$. Reducing
the adjoints modulo this polynomial gives a square coefficient matrix.
This is the matrix $B$ of Section~\ref{subsec:linear}. Its determinant
is nonzero exactly when the residual divisor spans the canonical
space, as required in Lemma~\ref{lem:trig-inc}.

This also explains the two successive removals in the incidence
calculation. The resultant in~\eqref{eq:res-bilin} records intersections
at a common endpoint on $D$. For the samples we check that it has
no common zero with $l_g$ on $R_a$. The remaining intersections
are therefore off $D$. Of these, the two secants in the same trigonal
fibre meet $\ell_a$ at its point on $E$. Subtracting them leaves the
$g$ points of the Scorza fibre.

\subsection{A second spin curve of genus four over \texorpdfstring{$\QQ$}{Q}}
Take the first row of~\eqref{eq:models}. The residual sextic $L_4$
has six nodes and its normalization $C=C_4$ has genus four.
The fibre of $\tau$ over $t=2$ represents $T$ and consists of the
three points $[u:v:1]$ given by
\[
76086v^3-545v^2-19138v-501=0,\qquad
11771u=76086v^2+16375v-11985.
\]
The four canonical coordinates are given by the adjoint cubics through
the six nodes. All these data, including the fibre as a divisor, are
defined over $\QQ$.
For each point $a$ of the fibres of $\tau$ over $2$ and $3$, the residual
incidence line cuts out the other two points of its trigonal fibre
and a reduced divisor of degree four spanning canonical space.
Lemma~\ref{lem:trig-inc} shows that $\eta=\OO_C(h-T)$ is an
ineffective theta characteristic and that the residual divisor is $D_a$.
We impose
\eqref{eq:comm} over the cubic residue field of a point in each fibre
and expand in a rational basis. This gives $2\cdot3\cdot4^3=384$ rows.

The script \texttt{scorza\_genus4\_over\_Q.m2} constructs the $384\times35$ rational matrix $\Pi$. It computes its kernel over
$\QQ$, which has dimension one, and prints its primitive integral generator
$F$ in the adjoint basis (see subsection~\ref{sec:equationadjoint} below).
Since $0\ne Q_\eta\in\ker(\Pi)\otimes_{\QQ}\C$ by
Proposition~\ref{prop:polar-property}, $F$ is the Scorza quartic.
Its Jacobian ideal in $\QQ[y_0,\ldots,y_3]$ has dimension zero.
Thus $X=V(F)\subset\PP^3_{\QQ}$ is geometrically smooth.

\subsection{Equation in the adjoint basis}\label{sec:equationadjoint}
Write $F=\sum_{i+j\le4}y_2^iy_3^j B_{ij}(y_0,y_1)$. The entries of row $(i,j)$
are the coefficients of $B_{ij}$ in descending powers of $y_0$. To fix the coordinates,
choose the primitive integral adjoints whose restrictions to $w=0$ are positive
multiples of $v^3,uv^2,u^2v,u^3$, respectively. These restrictions determine
the four adjoints uniquely, as checked by the script.
\begin{center}
\fontsize{7.2}{10}\selectfont\setlength{\tabcolsep}{1.0pt}
\begin{tabular}{@{}c r r r r r@{}}
\toprule
$(i,j)$ & \multicolumn{5}{c}{Coefficients of $B_{ij}$}\\
\midrule
(0,0) & 6860844623739 & -559619313936232 & 19261944434350458 & -216569254516198936 & 1195860165966044849 \\
(1,0) & 136655246564188 & -9980891387662140 & -88351997450946216 & -1139353668827264984 \\
(0,1) & 12999973749176 & -1433391846272388 & 139620729490315296 & -204670366897338004 \\
(2,0) & -855085115928192 & 378150775983089760 & 3605396675122354614 \\
(1,1) & 3136201985442372 & -315579936144721968 & -2780740649931247908 \\
(0,2) & -779019444973644 & 50307513364248312 & 681511993759230936 \\
(3,0) & -125677945824578404 & -6689351944835800556 \\
(2,1) & 95934413404623504 & 8055280888908013440 \\
(1,2) & -12348165915600396 & -3251251810959641820 \\
(0,3) & -1655602221959244 & 425676183425549564 \\
(4,0) & 3007417864291498165 \\
(3,1) & -4353000912863718552 \\
(2,2) & 2297275538696701272 \\
(1,3) & -516066322605841212 \\
(0,4) & 40935116904005215 \\
\bottomrule
\end{tabular}
\end{center}

\subsection{Geometric Picard number}
\begin{proposition}\label{prop:secant-picard}
For the Scorza surface $X$ of the spin curve $(C_4,\OO_{C_4}(h-T))$
in the secant construction one has $\NS(X_{\overline{\QQ}})=\Z H$,
where $H$ is the hyperplane class.
\end{proposition}
\begin{proof}
Using the primitive equation in the adjoint basis displayed above, we
apply the method of Theorem~\ref{thm:example-picard} at $p=23,29$.
The input and output of the controlled reduction calculation~\cite{Costa}
are supplied in the directory \texttt{secants}. Both reductions are smooth. At each prime the characteristic polynomial
of $p^{-1}\operatorname{Frob}_p$ on primitive $H^2$ is $(z+1)R_p(z)$. In the notation of
Theorem~\ref{thm:example-picard}, the first eleven coefficients of
$pR_p(z)$, in ascending order, are
\[
\begin{array}{c|rrrrrrrrrrr}
p&a_0&a_1&a_2&a_3&a_4&a_5&a_6&a_7&a_8&a_9&a_{10}\\\hline
23&23&-33&34&-45&43&-41&38&-31&35&-35&26\\
29&29&-49&30&0&0&-40&77&-82&58&-35&32
\end{array}
\]
The remaining coefficients follow by reciprocity. Each $R_p$ is
irreducible of degree $20$ with a nonintegral coefficient, so it has
no root of unity. The Tate
theorem gives geometric Picard number two for each reduction. Over
$\mathbb F_{p^2}$ the Artin--Tate formula gives the discriminant square class
of $-p^2 R_p(1)R_p(-1)$:
\[
\begin{array}{c c c c}
\toprule
 p & R_p(1) & R_p(-1) & \text{discriminant square class}\\
\midrule
 23 & 2/23 & 742/23 & -371\\
 29 & 8/29 & 832/29 & -26\\
\bottomrule
\end{array}
\]
If $\NS(X_{\overline{\QQ}})$ had rank two, its specializations would have
finite index in both lattices and their discriminants would agree modulo
squares. The two classes in the table are distinct. The hyperplane class $H$
is primitive since $H^2=4$ and the K3 lattice is even. Consequently
\[
 \NS(X_{\overline{\QQ}})=\mathbb Z H,\qquad H^2=4.
\]
This is the two-prime argument of van Luijk~\cite[Remark~3.2]{vL}.
\end{proof}

\subsection{Examples in genera five, six and seven}\label{sec:higher}
We now use the last three rows of~\eqref{eq:models}. Let
$n_g=\binom{g+3}{4}$. The ranks in the third column below are those
of the linear systems on the $n_g$ quartic coefficients. The last
column gives the rank of the middle catalecticant of the solution.
\[
\begin{array}{c c c c}
\toprule
g& n_g&\text{rank of the polar equations}&
\text{catalecticant rank}\\
\midrule
5&70&69&15\\
6&126&125&21\\
7&210&209&28\\
\bottomrule
\end{array}
\]
We sample the fibres of $\tau$ over $t=2,\ldots,g-1$. Each gives
three conjugate points $a$ at which to compute a fibre of $I_\eta$.
For each such $a$, the residual incidence line cuts out the other
two points of its trigonal fibre and a reduced divisor of degree $g$ spanning
canonical space. These assertions are tested over the cubic residue field
of $a$. Lemma~\ref{lem:trig-inc} then gives $\eta=\mathcal O_{C_g}(h-T)$,
$\eta^{\otimes 2}\simeq K_{C_g}$ and $h^0(C_g,\eta)=0$.
In particular the residual divisor is the unique $D_a\in|\eta(a)|$.

For each $a$ we impose~\eqref{eq:comm}, expanding the equations in a
rational basis of its residue field. We select $n_g-1$ independent rows
modulo $1000003$. All denominators in the rows used are units at this prime. A nonzero minor of this
order gives the same lower bound over $\QQ$. We verify over $\QQ$ that
the supplied nonzero integral quartic solves the selected equations.
By Proposition~\ref{prop:polar-property},
$Q_\eta$ belongs to this one-dimensional kernel. Thus its rational
generator is the Scorza quartic up to scale. For each primitive integral equation, the homogeneous
Jacobian ideal modulo $1000003$ has affine dimension zero. Properness of
the projective singular scheme gives geometric smoothness in characteristic
zero. At the same prime the middle catalecticants have ranks $15,21,28$,
respectively, so each has full rank over $\QQ$. The accompanying computation supplies the plane equations, canonical
adjoints, and quartic equations in those coordinates. In all three genera
the smooth quartic has dimension at least three. By the Grothendieck--Lefschetz
theorem its geometric Picard group is generated by the hyperplane class.

\begin{theorem}\label{thm:smooth567}
For $g=5,6,7$ the Scorza quartic of a general even spin curve of
genus $g$ is smooth and its middle catalecticant is an isomorphism.
\end{theorem}
\begin{proof}
For each of these genera, the pair $(C_g,\OO_{C_g}(h-T))$ of
Proposition~\ref{prop:models} and Lemma~\ref{lem:trig-inc} has an
ineffective theta characteristic and a reduced correspondence fibre.
The rank computation identifies its theta quartic up to scale. The
calculation modulo $1000003$
proves both smoothness and invertibility of its middle catalecticant.
Lemma~\ref{lem:open} now applies on $\Sc_g^+$. In particular no
dominance assertion for the family of trigonal curves is needed.
\end{proof}

\begin{remark}[Toward examples in higher genus]
Fixing a genus $g>7$, one can choose $E$ as a smooth projection of a rational normal curve of degree $e>3$, meeting the quartic $D$ transversely at $k$ distinct points in such a way that $g=3e-k-2$. Then, proceeding as above, one would find explicit examples of Scorza quartics of dimension $g-2$. However, the computational complexity increases with the genus.
\end{remark}

\section{The Scorza quartic of Bring's curve}\label{sec:bring}

We use the symmetries of Bring's curve of genus four to determine
the Scorza quartic of its invariant spin structure. The $S_5$-action
places the surface in a pencil and a single second polar determines
its parameter. We then prove that its geometric Picard number is $19$.
We recall the geometric facts about Bring's curve that we need
from Braden and Disney-Hogg~\cite{BDH}.

\subsection{The canonical model}

Put $p_j(x)=\sum_{i=1}^5x_i^j$, $W=\ker(p_1:\C^5\to\C)$ and
$H=\PP(W)$. We regard the power sums as forms on $W$ when working
in $H$. The aim of this section is to prove the next result.

\begin{theorem}\label{thm:bring}
Let $B=\{p_1=p_2=p_3=0\}\subset\PP^4$ be the Bring curve and let
$\Delta$ be its unique $S_5$-invariant theta characteristic.
Then $h^0(B,\Delta)=0$ and
\[
  [F(B,\Delta)]=[5p_4-3p_2^2]
  \qquad\text{in }\PP(\operatorname{Sym}^4W^*).
\]
The parameter of the Scorza quartic in the pencil $p_4+\lambda p_2^2$
is $\lambda_{\mathrm{Sc}}=-3/5$. The resulting surface in $H$ is a smooth
K3 surface of geometric Picard number $19$.
\end{theorem}

We identify the spin structure in Proposition~\ref{prop:spin} and
prove uniqueness of the quartic in Lemma~\ref{lem:bring-reduced}.
Propositions~\ref{prop:matrices} and~\ref{prop:singular} determine
its equation and smoothness. The Picard number is computed in
Proposition~\ref{prop:picard-bring}.

\begin{lemma}\label{lem:model}
The curve $B$ is smooth of genus four and its embedding in $H$ is
canonical. The quadric $Q=\{p_2=0\}\subset H$ containing $B$ is
smooth. The group $S_5$ acts on $B$ by permuting the coordinates.
\end{lemma}

\begin{proof}
For the bilinear form $x\cdot y=\sum_ix_iy_i$, the orthogonal
complement of $W$ is spanned by $(1,1,1,1,1)$, whose square is $5$.
Thus $p_2|_W$ is nondegenerate. At $(1,\omega,\omega^2,0,0)$, for
$\omega$ a primitive cube root of unity, $p_2=0$ and $p_3=3$. Hence
$B$ is a complete intersection of type $(2,3)$ in $H$. If the
Jacobian of $p_1,p_2,p_3$ had rank less than three at a point of $B$,
its five coordinates would satisfy a common nonzero polynomial of
degree at most two. If they were all equal, $p_1=0$ would force them
all to vanish. For two distinct values $a_0,b_0$ of multiplicities
$m,5-m$, the equation $ma_0+(5-m)b_0=0$ gives
$p_2=5ma_0^2/(5-m)$, again impossible at a projective point of $B$.

The Koszul resolution of the complete intersection gives connectedness.
By adjunction $K_B\simeq\OO_B(1)$, of degree six, so $g(B)=4$. The
same resolution gives $H^0(H,\mathcal{I}_B(1))=0$ and
$H^0(H,\mathcal{I}_B(2))=\C p_2$. The four independent linear forms
on $W$ thus give the full canonical system. Permutations preserve the
defining equations. For the identification of this model with Bring's
curve and the determination of its full automorphism group, see
\cite[Definition~2.1 and Proposition~2.11]{BDH}.
\end{proof}

\subsection{Points and divisors in a Fourier basis}

Fix $\zeta=\exp(2\pi i/5)$, set $s=(\zeta^3,1,\zeta^2,\zeta,\zeta^4)$
and write $u_j=(s_i^j)_{i=1}^5$ for $j\in\mathbb{Z}/5\mathbb{Z}$.
Summing fifth roots of unity gives
\begin{equation}\label{eq:orth}
  \sum_is_i^j=5\,\one_{j\equiv0\;(5)},\qquad
  u_j\cdot u_k=5\,\one_{j+k\equiv0\;(5)}.
\end{equation}
Consequently $u_1,\ldots,u_4$ form a basis of $W$. Write $t_j$ for
the dual coordinates, so that $x=\sum_{j=1}^4t_ju_j$.

\begin{lemma}\label{lem:coordinates}
The points $a,b,c,d$ of~\cite[\S2.1]{BDH} are $[u_2],[u_3],[u_1],[u_4]$,
respectively. In the coordinates of~\cite[Proposition~2.9]{BDH}, they are
\[
\begin{array}{ccl}
a &= [\zeta^2:\zeta:1:\zeta^3:\zeta^4] &=[\zeta u_2],\\
b &= [\zeta:\zeta^2:\zeta^3:1:\zeta^4] &=[\zeta^2u_3],\\
c &= [\zeta^3:1:\zeta^2:\zeta:\zeta^4] &=[u_1],\\
d &= [1:\zeta^3:\zeta:\zeta^2:\zeta^4] &=[\zeta^3u_4].
\end{array}
\]
\end{lemma}

\begin{proof}
The Hulek--Craig plane model has homogeneous equation
\[
  X(Y^5+Z^5)+(XYZ)^2-X^4YZ-2(YZ)^3=0.
\]
The points $a=[0:0:1]$ and $b=[0:1:0]$ are smooth, and $c,d$ lie over
the node $[1:0:0]$. In~\cite[Proposition~2.9]{BDH} the canonical map
is given by the cubics
\[
  (L_1,L_2,L_3,L_4)=
  (X^2Y-Y^2Z,\ X^2Z-YZ^2,\ XY^2-Z^3,\ XZ^2-Y^3).
\]
The first four coordinates of its image are given by multiplying the
column of cubics by the matrix
\[
  A=\begin{pmatrix}
    \zeta^3&-1&-\zeta^2&\zeta\\
    1&-\zeta^3&-\zeta&\zeta^2\\
    \zeta^2&-\zeta&-1&\zeta^3\\
    \zeta&-\zeta^2&-\zeta^3&1
  \end{pmatrix}.
\]
The fifth coordinate is minus the sum of the first four. At $a,b$
the projective $L$-coordinates are $[0:0:1:0]$ and $[0:0:0:1]$. In
the chart $X=1$, the branch $c$ has $Y=t,\ Z=t^4+O(t^5)$. Indeed,
setting $Z=Yv$ and dividing the equation by $Y^2$ gives
$-v+Y^3(1+v^5)+Y^2v^2-2Y^4v^3=0$. On the branch through $v=0$, the
implicit function theorem gives $v=Y^3+O(Y^4)$. Interchanging $Y,Z$
gives the branch $d$. The linear term of $L_1$ on the first branch
and that of $L_2$ on the second give limiting $L$-coordinates
$[1:0:0:0]$ and $[0:1:0:0]$. Thus the columns of $A$ correspond, in
order, to $c,d,a,b$. Changing signs for $d,a$ gives the
representatives displayed above. Reducing exponents modulo five
identifies them with the stated multiples of $u_j$.
Equation~\eqref{eq:orth} verifies that all four points satisfy
$p_1=p_2=p_3=0$.
\end{proof}

\begin{lemma}\label{lem:divisors}
The canonical sections $t_j|_B$ have zero divisors $D_j$ given by
\[
  \begin{array}{ll}
    D_1=2a+b+3d, & D_2=3b+c+2d,\\
    D_3=3a+2c+d, & D_4=a+2b+3c.
  \end{array}
\]
The meromorphic function $X/Z$ on the plane model has divisor
$3a+2b-4c-d$. In particular $2(3a+b-c)=D_3+\Div(X/Z)$.
\end{lemma}

\begin{proof}
Expanding the power sums using~\eqref{eq:orth} gives
\begin{align}
  p_2 &=10(t_1t_4+t_2t_3),\label{eq:p2}\\
  p_3 &=15(t_1^2t_3+t_1t_2^2+t_2t_4^2+t_3^2t_4).\label{eq:cubic}
\end{align}
Each $t_j=0$ cuts out two coordinate lines on $Q$. The restrictions
of the cubic to the four lines involved give the following
intersections.
\[
\begin{array}{lll}
\toprule
\text{Line}&p_3/15\text{ on the line}&\text{Intersection divisor with }B\\
\midrule
\overline{ca}&t_1t_2^2&2c+a\\
\overline{cb}&t_1^2t_3&c+2b\\
\overline{ad}&t_2t_4^2&2a+d\\
\overline{bd}&t_3^2t_4&b+2d\\
\bottomrule
\end{array}
\]
Intersection multiplicities add because the plane section of $Q$ is
the sum of its two lines as a divisor and the cubic contains neither
line.

On the plane model, $X=0$ meets the sextic only at $a,b$, and $Z=0$
meets it only at $b$ and the node below $c,d$. Near $a$, in the chart
$Z=1$, the equation gives $X=2Y^3+O(Y^4)$. By symmetry, near $b$ in
the chart $Y=1$ it gives $X=2Z^3+O(Z^4)$. At $c,d$ in the chart
$X=1$, the orders of $Z$ are respectively $4,1$. The resulting orders
of $X/Z$ are $3,2,-4,-1$, in agreement with~\cite[Corollary~2.5]{BDH}.
Adding the coefficients of this divisor to those of $D_3$ proves the
last assertion.
\end{proof}

\begin{proposition}\label{prop:spin}
The class $\Delta=\OO_B(3a+b-c)$ is the unique $S_5$-invariant theta
characteristic and it is ineffective.
\end{proposition}

\begin{proof}
Lemma~\ref{lem:divisors} gives $\Delta^{\otimes2}\simeq K_B$. Braden
and Disney-Hogg identify this class as the invariant one and prove
uniqueness~\cite[Corollary~5.10 and Theorem~5.11]{BDH}. To check
ineffectivity, Clifford's theorem gives $h^0(B,\Delta)\le2$. If
$h^0(B,\Delta)=1$, the unique effective divisor in the class would be
$S_5$-invariant. A point stabilizer for a faithful finite group action
on a smooth complex curve is cyclic: its action on the tangent line is
faithful, since a finite-order germ with derivative one is the
identity, as follows by iterating its first nonlinear Taylor term. The
maximum order of an element of $S_5$ is six. Every orbit on $B$
therefore has at least twenty points, ruling out an invariant effective
divisor of degree three.

If $h^0(B,\Delta)=2$, choose a basis $v,w$ of sections. The canonical sections
$v^2,vw,w^2$ are linearly independent since $v/w$ is nonconstant.
Extend them to a basis of $H^0(B,K_B)$. The canonical curve would
then lie on the rank-three quadric $Z_0Z_2-Z_1^2=0$, contradicting
Lemma~\ref{lem:model}. Hence $h^0(B,\Delta)=0$, which also verifies
that the characteristic is even.
\end{proof}

\subsection{The invariant pencil}
We use the pointwise polar identity of Proposition~\ref{prop:polar-property}
and write $P_v$ for directional differentiation along $v$. For a pair
$(x,y)\in I_\Delta$ write $D_{x,y}=\Div(h_{x,y})$.

\begin{remark}
A period description is also available. Theorem~2.10 of~\cite{BDH}
gives a normalized period matrix $\tau=\tau_0M$, where $M$ is the
integral matrix in that theorem and $\tau_0\simeq-0.5+0.186676\,i$.
Proposition~5.13 of the same paper reports a numerical check
identifying $\Delta$ with the class determined by the vector of
Riemann constants in the Riera--Rodr\'iguez homology basis. The polar
calculation below uses the divisor class of~\cite[Theorem~5.11]{BDH}
and Proposition~\ref{prop:polar-property} directly in canonical
coordinates.
\end{remark}

\begin{lemma}\label{lem:pencil}
Every $S_5$-stable line in $\operatorname{Sym}^4W^*$ is spanned by a
form $\alpha p_4+\beta p_2^2$.
\end{lemma}

\begin{proof}
The group acts on the line through the trivial or the sign character.
A form transforming by the sign character vanishes on each hyperplane
$x_i=x_j$ in $W$ since the corresponding transposition fixes that
hyperplane pointwise. The ten forms $x_i-x_j$ for $i<j$ are pairwise
nonproportional on $W$. Their product would divide the quartic, which
is impossible by degree. The character is therefore trivial.

Averaging over the group lifts an invariant form on $W$ to a symmetric
homogeneous polynomial on $\C^5$. Modulo $p_1$, the degree-four
monomials in the elementary symmetric generators are $e_4,e_2^2$.
Newton's identities give $e_2=-p_2/2$ and $p_4=2e_2^2-4e_4$ on $W$.
Independence of $p_4,p_2^2$ follows from the different values of
$p_4/p_2^2$ at $(1,-1,0,0,0)$ and $(1,1,-1,-1,0)$.
\end{proof}

\subsection{Second polars and the parameter of the quartic}

\begin{lemma}\label{lem:pair}
Both $(c,a)$ and $(c,b)$ belong to $I_\Delta$. Their associated
canonical divisors are $D_{c,a}=D_1$ and $D_{c,b}=D_3$.
\end{lemma}

\begin{proof}
The classes $\Delta(c-a)$ and $\Delta(c-b)$ are represented by the
effective divisors $2a+b$ and $3a$, respectively. By
Lemma~\ref{lem:divisors}, their residual divisors in $D_1,D_3$ are
$3d$ and $2c+d$. Since $\Delta^{\otimes2}\simeq K_B$, these are the
divisors of the unique sections up to scalar of $\Delta(a-c)$ and
$\Delta(b-c)$.
\end{proof}

\begin{lemma}\label{lem:bring-reduced}
The correspondence $I_\Delta$ is reduced. In particular
$F(B,\Delta)$ exists and is proportional to $Q_\Delta$.
\end{lemma}
\begin{proof}
The preceding computation gives $D_c=3a+b$ and $D_a=c+3d$,
where $D_x$ denotes the fibre of $I_\Delta$ above $x$.
At $(c,b)$ the first projection has a simple fibre point.
At $(c,a)$ the second projection has a simple fibre point, by
symmetry and the formula for $D_a$. Hence the correspondence is
smooth at both points: locally on the smooth surface $B\times B$
its defining equation has a nonzero derivative in a fibre direction.
Every irreducible component meets the fibre over $c$ since the first
projection is finite and each component is a curve. Thus $I_\Delta$
is generically reduced and, being a Cartier divisor, has no embedded
points. The conclusion follows from Lemma~\ref{lem:onefibre}, since
the general fibre is reduced in characteristic zero.
\end{proof}

\begin{proposition}\label{prop:matrices}
Write $F_{\alpha,\beta}=\alpha p_4+\beta p_2^2$ and
$M=15\alpha+25\beta$. In the basis $(u_1,u_2,u_3,u_4)$, the symmetric
matrices of $\frac14P_{u_1}P_{u_2}F_{\alpha,\beta}$ and
$\frac14P_{u_1}P_{u_3}F_{\alpha,\beta}$ are, respectively,
\[
  M_{c,a}=\begin{pmatrix}
    15\alpha&0&0&0\\0&0&0&0\\0&0&0&M\\0&0&M&0
  \end{pmatrix},\qquad
  M_{c,b}=\begin{pmatrix}
    0&0&0&0\\0&0&0&M\\0&0&15\alpha&0\\0&M&0&0
  \end{pmatrix}.
\]
Each has rank one precisely when $[\alpha:\beta]=[5:-3]$.
\end{proposition}

\begin{proof}
For $x,y,z\in W$, differentiating on $\C^5$ and restricting to $W$
gives
\begin{equation}\label{eq:polar}
  \tfrac14P_xP_yF_{\alpha,\beta}(z)
  =3\alpha\sum_ix_iy_iz_i^2
  +\beta\bigl((x\cdot y)p_2(z)+2(x\cdot z)(y\cdot z)\bigr).
\end{equation}
Indeed, $P_xP_yp_4=12\sum_ix_iy_iz_i^2$, while differentiating
$P_y(p_2^2)=4p_2(z)(y\cdot z)$ gives four times the expression
multiplying $\beta$ in~\eqref{eq:polar}. Restriction commutes with
these derivatives since their directions lie in $W$.

Write $z=\sum_jt_ju_j$. For the first pair, $u_1\cdot u_2=0$, and
\eqref{eq:orth} gives
\[
  \sum_is_i^3z_i^2=5(t_1^2+2t_3t_4),\qquad
  (u_1\cdot z)(u_2\cdot z)=25t_4t_3.
\]
For the second pair, $u_1\cdot u_3=0$, and
\[
  \sum_is_i^4z_i^2=5(t_3^2+2t_2t_4),\qquad
  (u_1\cdot z)(u_3\cdot z)=25t_4t_2.
\]
The contributing indices satisfy $j+k\equiv2\pmod5$ in the first sum
and $j+k\equiv1\pmod5$ in the second. The normalized polars are
therefore $15\alpha t_1^2+2Mt_3t_4$ and $15\alpha t_3^2+2Mt_2t_4$,
giving the two matrices.

The principal minor on indices $3,4$ in the first matrix and that on
indices $2,4$ in the second both equal $-M^2=-25(3\alpha+5\beta)^2$.
Rank one forces $M=0$. Conversely, for $[\alpha:\beta]\in\PP^1$ with
$M=0$, we have $\alpha\ne0$. Only the diagonal entry $15\alpha$
survives in each matrix and all order-two minors vanish. At $[0:1]$
both matrices have rank two.
\end{proof}

By Proposition~\ref{prop:spin}, Lemma~\ref{lem:bring-reduced} and
Proposition~\ref{prop:polar-property}, the Scorza quartic spans an
$S_5$-stable line. Lemma~\ref{lem:pencil} puts it in the pencil.
For either pair of Lemma~\ref{lem:pair}, its second polar has rank
one, so Proposition~\ref{prop:matrices} forces $[\alpha:\beta]=[5:-3]$.
The polars are multiples of $t_1^2,t_3^2$ respectively, as predicted
by the divisors $D_{c,a},D_{c,b}$. Either pair suffices to determine
the parameter.

\subsection{Singular members of the pencil}
Lemma~\ref{lem:pencil} identifies the invariant pencil with Hashimoto's
pencil~\cite{Hash,Dol18}. For $\alpha\ne0$ the classification below
is given by Dolgachev~\cite[Proposition~3]{Dol18}, with $t=-\lambda$.

\begin{proposition}\label{prop:singular}
The singular members of the pencil $\alpha p_4+\beta p_2^2$ are the double quadric $[0:1]$ and the four
members with $\lambda=\beta/\alpha$ in the table below. In each finite case
the singular points form one orbit and are ordinary nodes.
\[
\begin{array}{cccr}
\toprule
\lambda&\text{Multiplicities}&\text{Representative}&\text{Nodes}\\
\midrule
-13/20&1+4&(4,-1,-1,-1,-1)&5\\
-7/30&2+3&(3,3,-2,-2,-2)&10\\
-1/2&3+1+1&(0,0,0,1,-1)&10\\
-1/4&2+2+1&(1,1,-1,-1,0)&15\\
\bottomrule
\end{array}
\]
\end{proposition}

\subsection{Hashimoto's pencil and the geometric Picard number}
\label{sec:picard}

Since $-3/5$ is absent from the table in Proposition~\ref{prop:singular},
the surface $X=V(5p_4-3p_2^2)\subset\PP(W)$ is a smooth quartic K3 surface.
For a very general member of Hashimoto's pencil, the transcendental
lattice (the orthogonal complement of the N\'eron--Severi lattice in
integral second cohomology) has rank three and determinant
$-300$~\cite[(0.8)]{Hash}.
We show that the Picard number does not jump at $\lambda=-3/5$.

\begin{proposition}\label{prop:picard-bring}
The Scorza surface of Bring's invariant spin curve has geometric Picard
number $19$.
\end{proposition}

\begin{proof}
Hashimoto's computation gives geometric Picard number $22-3=19$
for the geometric generic member of the pencil. Specialization to
any smooth member preserves these independent divisor classes. More
precisely, one may first pass to a finite extension of the function
field over which a basis is defined and specialize at a point over
$\lambda=-3/5$ on the normalization of the base. The intersection
pairing is preserved, so the specialized classes are independent.
It remains to exclude Picard number $20$.

We use the rational model above. Substitute $x_5=-\sum_{i=1}^4x_i$.
For $p=13,17$ the ideal of the resulting quartic and its first partials
has affine dimension zero over $\mathbb{F}_p$, proving good reduction.
Normalizing the first nonzero coordinate of $(x_1:\cdots:x_4)$ to one
gives a disjoint enumeration of the projective points. The first two
columns give the results. The last two columns are conditional on
Picard number $20$; $\operatorname{sf}$ denotes the positive squarefree
part.
\begin{center}\small
\begin{tabular}{@{}rrrr@{}}
\toprule
$p$&$\#X(\mathbb{F}_p)$&possible $t_p$&
$\operatorname{sf}(4p^2-t_p^2)$, in the same order\\
\midrule
13&250&$-24,-11,2,15$&$1,555,42,451$\\
17&420&$-23,-6,11,28$&$627,70,115,93$\\
\bottomrule
\end{tabular}
\end{center}

Fix $\ell=1297$. Under the rank-twenty hypothesis, the orthogonal
complement $T_\ell$ of the geometric divisor classes in
$H^2_{\mathrm{\acute{e}t}}(X_{\overline{\mathbb{Q}}},\mathbb{Q}_\ell)$
is a nondegenerate Galois-stable plane. At each good prime in the
table, let $t_p$ be the trace of geometric Frobenius on this plane.
On divisor classes the trace is an integer multiple of $p$, since the
Galois action on the geometric N\'eron--Severi group has finite image
and the divisor cycle classes carry a Tate twist. Smooth proper base
change, the trace formula and purity~\cite{Deligne} give
\[
  t_p\in\mathbb{Z},\qquad
  t_p\equiv\#X(\mathbb{F}_p)-1\pmod{p},\qquad
  |t_p|\le2p.
\]
Indeed the full trace on $H^2$ is $\#X(\mathbb{F}_p)-1-p^2$. These
conditions give precisely the four possibilities in each row.

By Poincar\'e duality, Frobenius divided by $p$ is an isometry of
the same quadratic plane $T_\ell$ at both primes, after fixing a
trivialization of the value line of the cup product. A plane isometry
of determinant $-1$ has trace zero, whereas every entry $t_p$ is
nonzero. In a diagonal basis with Gram matrix
$\operatorname{diag}(a,b)$, a determinant-one isometry has the form
\[
  \begin{pmatrix}u&-bv\\av&u\end{pmatrix},\qquad u^2+abv^2=1.
\]
Thus $t_p=2pu$ and $4p^2-t_p^2=ab(2pv)^2$. All entries in the last
column are nonzero, so the square class must be the same at both
primes, namely $ab$ in
$\mathbb{Q}_\ell^\times/\mathbb{Q}_\ell^{\times2}$. But the four
integers in the first row are quadratic residues modulo $1297$ and the
four in the second are quadratic nonresidues. All are units at $1297$,
giving a contradiction.

The script \texttt{bring.py} verifies smoothness of both reductions,
the two point counts and the residue tests using Euler's criterion.
\end{proof}

\section{Singular Scorza quartics from cyclic triple covers}\label{sec:cyclic}

Singular Scorza quartics exist in every genus $g\ge 3$ by
\cite[Theorem~3.6]{CR}. Here we give a family in every even genus
$g\ge4$ with explicit correspondence fibres and two disjoint linear
spaces in the singular locus. The mechanism is the action of the deck
group on the canonical differentials.

\begin{theorem}\label{thm:even}
Let $k\ge3$ and let $A,B\in\C[x]$ be coprime squarefree polynomials of degree $k$.
Let $C$ be the smooth projective model of $y^3=A(x)B(x)^2$ with
$\pi=x\colon C\to\PP^1$ and $\sigma(x,y)=(x,\omega y)$, where
$\omega=e^{2\pi i/3}$. Let $R_1,\dots,R_{2k}$ be the points over the roots of
$AB$, $H=\pi^*\OO_{\PP^1}(1)$ and
\[
  \kappa=R_1+\cdots+R_{2k}-H .
\]
Then the following hold.
\begin{enumerate}
\item $C$ has genus $g=2k-2$ and is not hyperelliptic.
\medskip
\item $\kappa$ is an ineffective, hence even, theta characteristic, invariant
under $\sigma$.
\medskip
\item The Scorza quartic $F(C,\kappa)$ exists and equals $Q_\kappa$ up to a scalar.
\medskip
\item The eigenspaces $W_\omega,W_{\omega^2}\subset H^0(C,\omega_C)$ of $\sigma^*$
both have dimension $k-1$ and
$F(C,\kappa)\in\Sym^2W_\omega\otimes\Sym^2W_{\omega^2}$. Hence $V(F(C,\kappa))$ is
singular along the two disjoint linear subspaces
\[
  \Lambda_1=\{W_\omega=0\},\qquad\Lambda_2=\{W_{\omega^2}=0\}
\]
of $\PP(V_C)$, both isomorphic to $\PP^{k-2}$.
\end{enumerate}
In particular, for every even $g\ge4$ these spin curves form a family of dimension
$g-1$ of nonhyperelliptic ineffective spin curves with singular Scorza quartic.
\end{theorem}

\begin{proof}
Write $S_1$ and $S_2$ for the sums of the points over the roots of $A$ and of
$B$, respectively, and $H_\infty=\pi^*(\infty)$.

(1) The map $\pi$ is a cyclic triple cover, totally ramified exactly over
the $2k$ roots of $AB$. Since $3$ divides $\deg AB^2=3k$, the point $\infty$ is
not a branch point, and $H_\infty$ consists of three distinct points. By
Riemann--Hurwitz, $2g-2=-6+4k$, so $g=2k-2\ge4$. Suppose $C$ had a $g^1_2$.
Together with the $g^1_3$ given by $\pi$ it would map $C$ birationally onto a
curve of bidegree $(3,2)$ in $\PP^1\times\PP^1$, birationally because $2$ and
$3$ are coprime. That curve has arithmetic genus $2<g$, a contradiction.

(2) By Riemann--Hurwitz, $K_C\sim-2H+2(S_1+S_2)$, so $2\kappa\sim K_C$.
Moreover $\sigma$ fixes every $R_i$ and preserves $H$. Put $w=y^2/B(x)$, so that
$w^3=A^2B$. Then
\[
  \Div(y)=S_1+2S_2-kH_\infty,\qquad \Div(w)=2S_1+S_2-kH_\infty,
\]
and therefore $\kappa\sim(k-1)H_\infty-S_2$.

Let $f\in H^0(C,\OO_C((k-1)H_\infty-S_2))$ and write $f=f_0+f_1+f_2$ for its
$\sigma$-eigencomponents. They lie in the same space, because the divisor is
$\sigma$-invariant.
\begin{itemize}
\item $f_0$ is a polynomial in $x$ of degree at most $k-1$.
\item $f_1=y\,p(x)$ and $f_2=w\,  p'(x)$ with $ p,p'\in\C(x)$. By the displayed
divisors, $\Div({p})\ge-S_1-S_2+H_\infty$ and $\Div({p'})\ge-2S_1+H_\infty$.
The divisor of a function of $x$ has multiplicities divisible by $3$ at the
$R_i$. Hence $p$ and $p'$ are polynomials vanishing at $\infty$, that is,
$p=p'=0$.
\end{itemize}
Finally $f=f_0$ vanishes on $S_2$ exactly when it vanishes at the $k$ roots of
$B$, so $f=0$. Thus $h^0(C,\kappa)=0$.

(3) By Lemma~\ref{lem:onefibre} it suffices to find one reduced fibre.
Choose $c\in\C$ with $A(c)B(c)\ne0$ such that the fibre of
$A/B\colon\PP^1\to\PP^1$ through $c$ consists of $k$ distinct points
$c=c_1,\dots,c_k$ of $\C$, none of them a root of $B$; all but finitely many $c$
qualify. Let $x_0=(c,y_0)\in C$, $w_0=y_0^2/B(c)$ and $\beta=y_0/B(c)$, and put
\[
  N=\frac{B(x)}{B(c)}+\frac{y}{y_0}+\frac{w}{w_0},\qquad f=\frac{N}{x-c}.
\]
We check that $f$ is a nonzero section of $\OO_C(\kappa+x_0)$ and compute its
divisor.
\begin{itemize}
\item The three summands of $N$ have poles of order at most $k$ over $\infty$,
so $f$ has poles of order at most $k-1$ there.
\item $N$ vanishes on $S_2$, where $w$ has a simple zero, $y$ a double zero and
$B(x)$ a triple zero.
\item $N(\sigma^jx_0)=1+\omega^j+\omega^{2j}$, which vanishes for $j=1,2$ and
equals $3$ for $j=0$. So $f$ is regular at $\sigma x_0$ and $\sigma^2x_0$, and
has a simple pole at $x_0$.
\end{itemize}

Away from $S_2$ and $H_\infty$, multiplying $N=0$ by $w_0B(x)$ gives
$y^2+\beta B(x)\,y+\beta^2B(x)^2=0$, that is,
$y=\omega^{\pm1}\beta B(x)$. Cubing and using $y^3=AB^2$ gives
$A(x)/B(x)=A(c)/B(c)$. This gives $2k$ distinct zeros
$(c_j,\omega^{\pm1}\beta B(c_j))$ of $N$. Together with the $k$ simple
zeros on $S_2$, they exhaust the bound $3k$ on the degree of the pole
divisor of $N$. Hence all these zeros are simple and $N$ has pole
divisor $kH_\infty$. Of the three points over $c_1=c$, precisely
$\sigma x_0$ and $\sigma^2x_0$ are zeros of $N$. Dividing by $x-c$
cancels these two zeros and gives
\[
  D_{x_0}=\Div(f)+(k-1)H_\infty-S_2+x_0
  =\sum_{j=2}^k\bigl((c_j,\omega\beta B(c_j))+(c_j,\omega^2\beta B(c_j))\bigr),
\]
which consists of $2(k-1)=g$ distinct points.

(4) Consider, for $0\le m\le k-2$, the differentials
\[
  \alpha_m=\frac{x^mB(x)\,dx}{y^2}\in W_\omega,\qquad
  \beta_m=\frac{x^m\,dx}{y}\in W_{\omega^2}.
\]
A local computation shows that they are holomorphic:
\begin{itemize}
\item at a point of $S_1$, $\alpha_m$ has order at least $0$ and $\beta_m$ at least $1$,
\item at a point of $S_2$, $\alpha_m$ has order at least $1$ and $\beta_m$ at least $0$,
\item at the points of $H_\infty$ both have order $k-2-m\ge0$.
\end{itemize}
These are $2(k-1)=g$ independent forms, hence a basis, and $\dim
W_\omega=\dim W_{\omega^2}=k-1$.

A quartic monomial with $r$ factors in $W_\omega$ and $4-r$ in $W_{\omega^2}$ is
$\sigma$-invariant if and only if $r+2(4-r)\equiv0\pmod 3$, that is $r=2$. By
Proposition~\ref{prop:polar-property}, $Q_\kappa$ is $\sigma$-invariant and nonzero, so
$Q_\kappa\in\Sym^2W_\omega\otimes\Sym^2W_{\omega^2}$. Such a form vanishes to
order at least two along $\Lambda_1$ and along $\Lambda_2$. These subspaces are
disjoint, since the two eigenspaces together span $V_C^\vee$.
By~(3), $F(C,\kappa)=Q_\kappa$ up to a scalar.

The partitioned branch divisor depends on $2k-3=g-1$ parameters
modulo $\operatorname{PGL}_2$. For a fixed curve the deck group is
one of finitely many subgroups of its finite automorphism group,
and each quotient determines the branch data up to projective
equivalence and interchange of the two types. The map to spin
moduli thus has finite fibres.
\end{proof}

\begin{remark}\label{rem:geom}
By the orders computed in~(4), all the $\beta_m$ vanish at the points of $S_1$
and all the $\alpha_m$ at the points of $S_2$. Hence $\Lambda_2$ contains the
canonical images of the $k$ ramification points over the roots of $A$ and
$\Lambda_1$ those over the roots of $B$. For $g=4$, $V(F(C,\kappa))\subset\PP^3$
is a quartic surface singular along two skew lines.
\end{remark}

\begin{remark}[The parity obstruction]\label{rem:odd}
For a cyclic triple cover of $\PP^1$ with deck generator $\sigma$,
the class $\kappa=\sum R_i-H$ is the unique invariant theta
characteristic. Indeed $1+\sigma+\sigma^2$ acts as zero on the
Jacobian since the norm factors through $\Pic^0(\PP^1)$.
A fixed two-torsion class is therefore killed by both $2$ and $3$.

Choose an unbranched point at infinity. If the branch types have
sizes $a>b$, choose the generator so that the equation is
$y^3=A(x)B(x)^2$ with $\deg A=a$, $\deg B=b$. Then
$m=(a+2b)/3$ is integral and $a-b\ge3$. The divisor of $y$ gives
$\kappa\sim(m-1)H_\infty-S_2$. Since $b\le m-1$, the polynomial
$B(x)$ gives a nonzero section. Thus ineffectivity requires equal
branch counts, forcing even genus. This obstruction concerns the
invariant characteristic of a cyclic triple cover.
\end{remark}

\medskip
\noindent\textbf{Computational material.}
The accompanying archive contains the rational equations, the
verification scripts and the input and output files for the Frobenius
computations. Its \texttt{README.txt} lists the commands needed to
reproduce the checks. The directories \texttt{contact}, \texttt{secants}
and \texttt{bring} correspond to Sections~\ref{sec:example},
\ref{sec:trig} and~\ref{sec:bring}, respectively.

\medskip
\noindent\textbf{AI usage statement.} The authors used AI tools for
exploratory computations, bibliographic searches, proof checking,
script development, verification of computations over finite fields
and over $\QQ$, and drafting and editing the text. The authors take
full responsibility for the content of this article.

\end{document}